\documentclass[a4paper,12pt,reqno]{amsart}
\usepackage{amsmath,amsfonts,amssymb,amsthm}
\usepackage[utf8]{inputenc}
\usepackage{url}
\newtheorem{theorem}{Theorem}[section]
\newtheorem{lemma}[theorem]{Lemma}
\newtheorem{proposition}[theorem]{Proposition}

\theoremstyle{definition}

\newtheorem{example}[theorem]{Example}
\theoremstyle{remark}
\newtheorem{remark}[theorem]{Remark}
\allowdisplaybreaks[2]
\newcommand{\DI}{\mathcal D_{\rm I}}
\newcommand{\DII}{\mathcal D_{\rm II}}
\newcommand{\Dminus}{\mathcal D_-}
\newcommand{\Dplus}{\mathcal D_+}
\newcommand{\Dphi}{\mathcal D_{\varphi}}
\newcommand{\R}{\mathbb R}
\newcommand{\N}{\mathbb N_0}
\newcommand{\Cov}{\operatorname{Cov}}
\newcommand{\Var}{\operatorname{Var}}
\newcommand{\diag}{\operatorname{diag}}
\title[Adjacent Macdonald-product polynomials]{Scalar Orthogonal Polynomials for Adjacent Macdonald-Product Weights: Composition Orthogonality and Structural Properties}
\author{Sergei Kalmykov$^{1,2,3}$}
\address{$^{1}$School of Mathematical Sciences, CMA-Shanghai, Shanghai Jiao Tong University, 800 Dongchuan RD, Shanghai 200240, China}
\address{$^{2}$ Department of Mathematics and Computer Sciences
Saint Petersburg State University, Saint Petersburg, 14 line of Vasilievsky island, 29, 199178, Russia}
\address{$^{3}$Institute of Applied Mathematics, Khabarovsk Division, Far Eastern Branch, Russian Academy of Sciences, 680000, Khabarovsk, Russia}
\email{kalmykovsergei@sjtu.edu.cn} 

\author{Vinay Shukla$^{4,5,\#}$}
\thanks{$^{\#}$Corresponding author.}
\address{$^{3}$School of Mathematical Sciences,  Shanghai Jiao Tong University, 800 Dongchuan RD, Shanghai 200240, China} 
\address{$^{4}$School of Computer Science Engineering and Technology, Bennett University, Greater Noida, India} 
\email{vinayshukla4321@gmail.com, vnshukla01@sjtu.edu.cn}

\begin{document}
\begin{abstract}
We study monic scalar orthogonal polynomials for the weight $W_{\alpha,\nu}(x)=x^\alpha\rho_\nu(x)\allowbreak\rho_{\nu+1}(x)$, where $\rho_\nu(x)=2x^{\nu/2}\allowbreak K_\nu(2\sqrt x)$. On the maximal domain $\alpha>\max\{-1,\allowbreak-\nu-1,\allowbreak-2\nu-2\}$, we establish composition orthogonality, moment determinacy and polynomial completeness. We prove simultaneous strict zero interlacing with the neighboring square-Macdonald families on their common domain, as well as finite-shift interlacing. In the invariant coordinates $b=\alpha+\nu+1$ and $\eta=(\nu+1/2)^2$, every zero increases strictly with $b$ and decreases strictly with $\eta$, including at zero asymmetry, yielding strictly negative curvature at the reflection-fixed slice. Classical Stieltjes representations of Bessel quotients yield complete Bernstein multipliers; a finite Gram-sign and triangular-factorization argument gives strict alternating connection coefficients. The corresponding differential-functional identities imply that every lower-degree coefficient in the Euler expansion is nonzero, with a prescribed alternating sign, also for arbitrary admissible two-order Macdonald products. These results yield norm and Hankel determinant inequalities, a cumulative inequality for recurrence coefficients and explicit quadratic lower bounds on the respective admissibility domains. The connections with known Prudnikov and multiple-orthogonality constructions are also established.

\end{abstract}
\maketitle

\section{Introduction}\label{sec:introduction}
The scaled Macdonald functions $\rho_\nu(x)=2x^{\nu/2}K_\nu(2\sqrt x)$ occur in scalar and multiple orthogonality and in integral representations of nonclassical polynomial families. Their products provide positive weights with explicit Mellin transforms, but explicit moments alone do not generally determine qualitative properties of the associated orthogonal polynomials in a useful form. In particular, parameter dependence, comparison with related measures, and the action of differential operators on the polynomial basis are distinct questions. We study these questions for the single positive product weight
\begin{equation}\label{eq:weight}
 W_{\alpha,\nu}(x)=x^\alpha\rho_\nu(x)\rho_{\nu+1}(x),\qquad x>0,
\end{equation}
and the monic polynomials $Q_n^{(\alpha,\nu)}$ satisfying
\[
 \int_0^\infty x^k Q_n^{(\alpha,\nu)}(x)W_{\alpha,\nu}(x)\,dx=0,
 \qquad 0\le k<n.
\]
Although this measure involves two consecutive Macdonald orders, the orthogonality is scalar: all conditions are imposed with respect to their product, rather than separately with respect to its factors. Our aim is to connect the analytic properties of the Macdonald functions with the zero, connection and recurrence structures of this scalar family.

The product itself and its basic Mellin and differential identities are known. Yakubovich \cite{Yakubovich2021Composition} develops the method of composition orthogonality for nonclassical weights, treats scalar orthogonal polynomials for square-Macdonald weights and points to the adjacent-product problem. His work on ultra-exponential weights \cite{YakubovichPrudnikov} supplies the associated-polynomial transform and a scalar family that contains, after dilation, the slice $\nu=-1/2$ of \eqref{eq:weight}. Van Assche and Yakubovich \cite{VanAsscheYakubovichMacdonald} study multiple orthogonality for the separate weights $\rho_\nu,\rho_{\nu+1}$. These multiple-orthogonality conditions are different from scalar orthogonality for their product. More recently, Wolfs's hypergeometric-moment theory \cite{WolfsHypergeometricMoments} provides an embedding of our rescaled measure as a base weight. The scalar sequence corresponds to a boundary multi-index; the hypotheses of the near-diagonal type-II theorem do not cover this index for general degree. 

A first question is how far the composition construction extends in the real parameter plane. The natural admissibility domain of \eqref{eq:weight} is
\[
 \DI=\{(\alpha,\nu):\alpha>\max(-1,-\nu-1,-2\nu-2)\}.
\]
The part of this domain on which the auxiliary Laguerre density defines a finite classical measure is a proper subset. The composition transfer is valid on all of $\DI$, because it is the combined kernel and density that enter the integral. Moreover, the parameter reflection
\[
 (\alpha,\nu)\longmapsto(\alpha+2\nu+1,-\nu-1)
\]
leaves the scalar weight unchanged. It provides a representative of every admissible scalar family for which the classical Laguerre construction is available. The resulting finite system agrees exactly with the Hankel moment system, without requiring an infinite Fourier--Laguerre expansion. The same reflection suggests the coordinates $b=\alpha+\nu+1$, $d=\nu+1/2$ and $\eta=d^2$. We prove that $(b,\eta)$ identifies the complete monic sequence. Moment determinacy and polynomial completeness, established separately on the maximal domain, provide the measure-theoretic basis for the subsequent spectral interpretation.

The second question concerns the comparative distribution of zeros. The adjacent weight is related to its neighboring square-Macdonald weights by simple multiplier ratios: with
\[
 H(x)=x^\alpha\rho_\nu^2(x),\qquad V_1(x)=x^\alpha\rho_{\nu+1}^2(x),
 \qquad V_2(x)=xH(x),
\]
the ratios $W(x)/H(x)$ and $V_1(x)/W(x)$ are both $r_\nu(x)=\rho_{\nu+1}(x)/\allowbreak\rho_\nu(x)$, \linebreak[4]whereas $V_2(x)/W(x)=\allowbreak r_{-\nu-1}(x)$. Their strict monotonicity and their comparison with the multiplier $x$ permit a unified application of classical Markov and Christoffel principles \cite{Gautschi2004, Szego1975}. Our direct comparison of the two square weights uses the double-Christoffel transform and yields a simultaneous three-family interlacing chain. In addition, the two comparisons with base weight $W$ remain valid on $\DI$, even where $H$ is not admissible. These comparisons lead to finite-shift interlacing on explicit sufficient parameter ranges.

Parameter reflection also gives a question not answered by ordinary monotonicity in $\alpha$ and $\nu$: how do the zeros vary with asymmetry when $b$ is held fixed? The underlying Bessel-product and order-derivative comparisons have close antecedents in Yang and Zheng \cite[Theorems 2.6, 2.9 and Remark 2.10]{YangZheng2017}. Here, the Bessel-product integral and a strict covariance argument are combined with the zero-variation formula to establish, for $\xi_{n,j}=z_{n,j}(W)$,
\[
 \partial_b\xi_{n,j}>0,\qquad \partial_\eta\xi_{n,j}<0.
\]
The second inequality includes the right derivative at $\eta=0$. In particular, for fixed $b$, the reflection-fixed slice $d=0$ is the unique maximum of every ordered zero, with $\partial_d^2\xi_{n,j}(b,0)<0$. Thus, the parameter symmetry describes not only the equivalence of scalar measures but also a strict extremal property of their zeros.

The third question is whether the changes in measure determine the signs of all connection coefficients, and whether those signs are related to the action of the Euler operator $E=xD_x$. The analytic input is Ismail's Stieltjes quotient formula \cite{Ismail1977Quotients}, which makes the Macdonald ratio a complete Bernstein multiplier with a nonzero integral component. We use the established complete Bernstein and measure-modification framework \cite{GutlebOlverSlevinsky2025, SchillingSongVondracek2012}. In particular, the Bernstein-function and M-matrix sign mechanism is already present in \cite[Lemma 2.16, Theorem 2.18 and Corollary 2.19]{GutlebOlverSlevinsky2025}. Our finite argument starts with a strict Cauchy-kernel pairing identity in the original orthogonal basis. It gives strict signs of every mixed Gram off-diagonal entry. A signed triangular elimination then proves strict nonvanishing of the connection coefficients in both directions, rather than only weak sign restrictions. This reasoning requires finite polynomial integrals and does not assume bounded triangular similarity on an infinite-dimensional Hilbert space.

The known differential identities for Macdonald functions give a further consequence of these strict Gram signs. Applying the associated functional identities to products of orthogonal polynomials determines the signs in the Euler expansion
\[
 (EQ_n)(x)=nQ_n(x)+\sum_{j<n}a_{n,j}Q_j(x),
 \qquad (-1)^{n+j+1}a_{n,j}>0\quad(0\le j<n).
\]
The corresponding square-weight result holds on its maximal domain, and the same mechanism extends to arbitrary two-order products $x^\alpha\rho_p(x)\rho_q(x)$ on their exact admissibility domain. The diagonal mixed Gram identities also yield strict norm and Hankel determinant bounds by monic minimization. Combining the Euler signs with the multiplication--Euler commutator gives, for the square and adjacent families, the cumulative recurrence inequality
\[
 \beta_n\sum_{k=0}^{n-1}\beta_k>
 \sum_{k=0}^{n-1}\beta_k^2+2\sum_{k=1}^n\gamma_k,
 \qquad n\ge1,
\]
where $\beta_n,\gamma_n$ denote the respective monic recurrence coefficients. Strict concavity of the Macdonald ratios supplies additional lower bounds; in particular, $\beta_n^W>((b+2n)^2-d^2)/4$ for the adjacent family. These estimates illustrate how differential and measure-modification information can yield quantitative recurrence inequalities without explicit formulas for the polynomials. They do not assert full recurrence asymptotics.

The contribution of the paper is therefore the scalar structural theory and its parameter geometry, together with the quantitative consequences of the strict sign mechanism. The remainder of the paper is structured as follows:
Section~\ref{sec:measure} establishes the maximal
admissibility domain, reflection symmetry and
determinacy of the adjacent Macdonald-product measure.
Section~\ref{sec:composition} develops composition
orthogonality and a finite Laguerre realization
throughout the admissible domain.
Section~\ref{sec:zeros} reveals the geometry of the
zeros through simultaneous interlacing, strict
parameter sensitivity and finite-shift comparisons.
Section~\ref{sec:connections} establishes strict
sign patterns for the connection and Euler-expansion
coefficients.
Section~\ref{sec:inequalities} translates these
structural properties into norm and Hankel determinant
inequalities and quantitative recurrence bounds.
Section~\ref{sec:associated} explores the associated
transforms and their connections with existing
multiple-orthogonality constructions.
Section~\ref{sec:conclusions} discusses the scope
of the results and remaining open questions, while
Appendix~\ref{app:reciprocal} provides a reciprocal-weight
estimate and an exact low-degree illustration.

\section{The adjacent Macdonald-product measure}\label{sec:measure}
\subsection{Admissibility and moments}
For every real $\lambda$ and $x>0$, the classical integral, reflection and shift relations (cf. \cite[Sections 10.27, 10.29, 10.32]{DLMF} and \cite[Section 3]{Yakubovich2021Composition}) are
\begin{align}
 \rho_\lambda(x)&=\int_0^\infty t^{\lambda-1}e^{-t-x/t}\,dt>0, & \rho_\lambda(x)&=x^\lambda\rho_{-\lambda}(x),\label{eq:rho}\\
 \rho_\lambda'(x)&=-\rho_{\lambda-1}(x), & \rho_{\lambda+1}(x)&=\lambda\rho_\lambda(x)+x\rho_{\lambda-1}(x).\label{eq:rho-shift}
\end{align}
The integral converges for all such orders since both exponential factors dominate fixed powers at their respective endpoints. 

For fixed real $\lambda$, the small-$x$ and large-$x$ asymptotics are
\begin{equation}\label{eq:endpoints}
 \rho_\lambda(x)\sim\begin{cases}
 \Gamma(\lambda),&\lambda>0,\\
 \log(1/x),&\lambda=0,\\
 \Gamma(-\lambda)x^\lambda,&\lambda<0,
 \end{cases}\quad(x\to 0),\qquad
 \rho_\lambda(x)\sim\sqrt\pi x^{\lambda/2-1/4}e^{-2\sqrt x}\quad(x\to\infty).
\end{equation}
The positive-order origin limit follows by dominated convergence, the negative-order limit by reflection, and the zero-order logarithm and the tail by the standard Bessel asymptotics \cite[Sections 10.30, 10.40]{DLMF} (see also \cite{Arthur_Tricomi_book_Vol_2}).

\begin{proposition}\label{prop:domains}
For real $\alpha,p,q$, the weight $x^\alpha\rho_p(x)\rho_q(x)$ has finite zeroth moment, and then all nonnegative polynomial moments, precisely when
\begin{equation}\label{eq:product-domain}
 \alpha+1+\min(p,0)+\min(q,0)>0.
\end{equation}
In particular the exact domain for $W=W_{\alpha,\nu}$ is
\begin{equation}\label{eq:DI}
 \DI=\{(\alpha,\nu):\alpha>\max(-1,-\nu-1,-2\nu-2)\}.
\end{equation}
Set $ H(x)=x^\alpha\rho_\nu^2(x),~ V_1(x)=x^\alpha\rho_{\nu+1}^2(x),~ V_2(x)=xH(x).$
Their respective exact domains are
\begin{align*}
 \Dminus&=\{\alpha>\max(-1,-2\nu-1)\},\\
 \Dplus&=\{\alpha>\max(-1,-2\nu-3)\},\\
 \mathcal D_{V_2}&=\{\alpha>\max(-2,-2\nu-2)\}.
\end{align*}
As subsets of the parameter plane, $\Dminus\subsetneq\DI\subsetneq\Dplus$ and $\DI\subsetneq\mathcal D_{V_2}$. The common domain of $H,W,V_1$ is $\Dminus$, whereas $V_1,V_2$ can both be compared with $W$ throughout $\DI$.
\end{proposition}
\begin{proof}
At zero, the product is asymptotic to a positive constant times $x^m(\log(1/x))^\ell$, with $m=\alpha+\min(p,0)+\min(q,0)$ and $\ell$ the number of zero orders. 
The substitution \(x=e^{-y}\) transforms the integral $\int_0^\epsilon x^m
\left(\log\frac1x\right)^\ell dx$ into $\int_{\log(1/\epsilon)}^\infty
e^{-(m+1)y}y^\ell dy$
which, for \(\ell=0,1,2\), converges precisely when \(m>-1\). At infinity the product $x^\alpha\rho_p(x)\rho_q(x)$ is asymptotic to $\pi x^{\alpha+(p+q)/2-1/2}e^{-4\sqrt x}$, so every nonnegative polynomial moment is integrable there. The same origin condition suffices for all these moments. Substitution of the indicated orders gives all domains. The inclusions follow by comparing the maximum thresholds; strictness globally follows, for instance, from $(0,-1/2)\in\DI\setminus\Dminus$, $(-1/2,-1)\in\Dplus\setminus\DI$ and $(-3/2,1)\in\mathcal D_{V_2}\setminus\DI$.
\end{proof}

For complex $s$ satisfying $\Re s+\min(p,0)+\min(q,0)>0$, the product Mellin integral (cf. \cite[Section 3]{Yakubovich2021Composition}) is
\begin{equation}\label{eq:general-mellin}
 \int_0^\infty x^{s-1}\rho_p(x)\rho_q(x)\,dx
 =\frac{\Gamma(s)\Gamma(s+p)\Gamma(s+q)\Gamma(s+p+q)}{\Gamma(2s+p+q)}.
\end{equation}
Indeed, by \eqref{eq:endpoints} the absolute Mellin integral is finite on the stated half-plane. Inserting the two positive Macdonald kernels into the absolute integral, Tonelli gives the required absolute integrability of the triple integral. Thus, Fubini and the gamma integral yield
\begin{align*}
 &\int_0^\infty x^{s-1}\rho_p(x)\rho_q(x)\,dx=\int_0^\infty\!\!\int_0^\infty t^{p-1}u^{q-1}e^{-t-u}
     \left(\int_0^\infty x^{s-1}e^{-x(1/t+1/u)}\,dx\right)dt\,du\\
 &\quad=\Gamma(s)\int_0^\infty\!\!\int_0^\infty
    \frac{t^{s+p-1}u^{s+q-1}}{(t+u)^s}e^{-t-u}\,dt\,du.
\end{align*}
The substitution $t=rv$, $u=r(1-v)$, with Jacobian $r$, separates the last integral into
\[
 \Gamma(s)\int_0^\infty r^{s+p+q-1}e^{-r}\,dr
 \int_0^1 v^{s+p-1}(1-v)^{s+q-1}\,dv
 =\Gamma(s)\Gamma(s+p+q)B(s+p,s+q).
\]
The real parts of all gamma and beta integral arguments are positive under the stated condition. This proves \eqref{eq:general-mellin}, and \eqref{eq:endpoints} proves necessity of its half-plane of absolute convergence. In particular, for $u_\nu(x)=\rho_\nu(x)\rho_{\nu+1}(x)$, the duplication formula

gives
\begin{equation}\label{eq:adj-mellin}
 \int_0^\infty x^{s-1}u_\nu(x)\,dx
 =\frac{\sqrt\pi}{4^{s+\nu}}\frac{\Gamma(s)\Gamma(s+\nu)\Gamma(s+2\nu+1)}{\Gamma(s+\nu+1/2)},
\end{equation}
for $\Re s>\max(0,-\nu,-2\nu-1)$. These are direct convergence statements, not claims about integrals defined by meromorphic continuation.

\subsection{Reflection, invariant coordinates and identification}
Write $b=\alpha+\nu+1$, $d=\nu+1/2$, $\delta=|d|$, and $\eta=d^2$. By \eqref{eq:rho}, the parameter involution
\begin{equation}\label{eq:reflection}
 \mathcal R(\alpha,\nu)=(\alpha+2\nu+1,-\nu-1)
\end{equation}
leaves $W$ pointwise unchanged, since
\[
 x^{\alpha+2\nu+1}\rho_{-\nu-1}(x)\rho_{-\nu}(x)
 =x^\alpha\rho_{\nu+1}(x)\rho_\nu(x).
\]
Applying $\mathcal R$ twice gives the original pair. In the new coordinates, it fixes $b$ and reverses $d$. Conversely, $\alpha=b-d-1/2$ and $\nu=d-1/2$; hence the two pairs corresponding to $d$ and $-d$ are exactly the reflected pairs. Using the definition of Macdonald functions gives
\begin{equation}\label{eq:canonical}
 \mathcal W_{b,\delta}(x)
 =4x^{b-1/2}K_{\delta-1/2}(2\sqrt x)
 K_{\delta+1/2}(2\sqrt x),
 \qquad b>0,\quad 0\le\delta<b+\tfrac12.
\end{equation}
We also write $W(b,d;x)=\mathcal W_{b,|d|}(x)$
when working with the signed coordinate $d$.
The domain follows by rewriting the three inequalities in \eqref{eq:DI} as $b>0$, $b+1/2\pm d>0$. Under reflection, the transformed square weights are
\[
 x^{\alpha+2\nu+1}\rho_{-\nu-1}^2(x)=V_1(x)/x,\qquad
 x^{\alpha+2\nu+1}\rho_{-\nu}^2(x)=V_2(x).
\]
Thus $H$ becomes $V_1/x$, admissible iff $\alpha>\max(0,-2\nu-2)$ by \eqref{eq:product-domain}, and $V_1$ becomes $V_2$. Since $\mathcal R$ is an involution, $V_2$ becomes $V_1$. No invariance of $H$ itself is asserted.

On $\DI$, putting $s=k+\alpha+1$ in \eqref{eq:adj-mellin} gives the raw moments and their normalized ratios:
\begin{align}
 \mu_k&=\frac{\sqrt\pi}{4^{k+b}}
 \frac{\Gamma(k+b+1/2-d)\Gamma(k+b)\Gamma(k+b+1/2+d)}{\Gamma(k+b+1/2)},\label{eq:moments}\\
 \frac{\mu_k}{\mu_0}&=4^{-k}\frac{(b+1/2-d)_k(b)_k(b+1/2+d)_k}{(b+1/2)_k},\label{eq:normalized}\\
 R_k:=\frac{\mu_{k+1}}{\mu_k}&=\frac{(k+b)((k+b+1/2)^2-\eta)}{4(k+b+1/2)}.\label{eq:momentratio}
\end{align}
The corresponding weighted Mellin integral follows by replacing $k$ with $z-1$ in \eqref{eq:moments}, on $\Re z+b-1>0$, $\Re z+b-1/2>|d|$. For fixed $b$ each normalized moment of positive index is strictly decreasing in $\eta$, since its numerator contains $\prod_{\ell=0}^{k-1}[(b+1/2+\ell)^2-\eta]$ with all factors positive. We will prove zero monotonicity separately.

For any of the admissible weights $u$, write $p_n^u$ for its monic OPS, $h_n^u=\int(p_n^u(x))^2u(x)$, $\Delta_n^u=\det(\int x^{i+j}u(x))_{i,j=0}^{n-1}$ with $\Delta_0^u=1$, and set $Q_n=p_n^W$ on \(\mathcal D_{\rm I}\) and \(P_n=p_n^H\) on \(\mathcal D_-\). We use OPS for an orthogonal-polynomial sequence. Superscripts on $h,\Delta,\beta,\gamma$ are omitted for $W$ when no ambiguity arises. Positivity of the moment Gram matrix gives existence and uniqueness of the monic sequence, and all its zeros are positive and simple. We use the standard recurrence and norm identities \cite{Gautschi2004, Szego1975}
\begin{equation}\label{eq:recurrence}
 xp_n^u(x)=p_{n+1}^u(x)+\beta_n^u p_n^u(x)+\gamma_n^u p_{n-1}^u(x),\quad
 h_n^u=\frac{\Delta_{n+1}^u}{\Delta_n^u},\quad
 \gamma_n^u=\frac{h_n^u}{h_{n-1}^u}\ (n\ge1),
\end{equation}
where $p_{-1}^u=0$, $p_0^u=1$, $\gamma_0^u=0$, and $\beta_n^u=\int x(p_n^u(x))^2u(x)/h_n^u>0$. The orthonormal normalization is $p_n^u/\sqrt{h_n^u}$. Exact weight equality implies invariance under \eqref{eq:reflection} of the moments, determinants, polynomial sequences, norms, recurrence coefficients and zeros for $W$.

\begin{theorem}\label{thm:identification}
Two admissible parameter pairs give the same complete monic sequence in the same variable $x$ if and only if they have the same $(b,\eta)$, equivalently, they coincide or are related by \eqref{eq:reflection}.
\end{theorem}
\begin{proof}
Suppose two admissible parameter pairs give the same complete monic sequence. Since $Q_0=1$ and $Q_0,\ldots,Q_k$ form a basis of the polynomials of degree at most $k$, there are unique coefficients $A_{k,j}$ such that
\[
 x^k=\sum_{j=0}^k A_{k,j}Q_j(x).
\]
Integrating against either of the two weights annihilates all terms with $j\ge1$. Thus $\mu_k=A_{k,0}\mu_0$, so both normalized moment sequences agree. Since $R_k=(\mu_{k+1}/\mu_0)/(\mu_k/\mu_0)$, all the ratios $R_k$ agree as well. From \eqref{eq:momentratio},
\[
 4R_k=(k+b)(k+b+1/2)-\eta\frac{k+b}{k+b+1/2}.
\]
The term involving $\eta$ remains bounded as $k\to\infty$, and the quadratic term gives
\[
 \lim_{k\to\infty}\frac{4R_k-k^2}{k}=2b+1/2.
\]
Hence the ratios determine $b$. With $b>0$ known, the relation at $k=0$ determines
\[
 \eta=(b+1/2)^2-\frac{4(b+1/2)}{b}R_0.
\]
Thus the two pairs have the same $(b,\eta)$. Conversely, equal $(b,\eta)$ gives exact weight equality by \eqref{eq:canonical}, so uniqueness of the monic sequence applies. 
\end{proof}

\begin{remark}[Known Prudnikov slice]\label{rem:prudnikov}
At $d=0$ (that is, $\nu=-1/2$ and $\alpha>-1/2$), $W(x)=\pi x^{\alpha-1/2}e^{-4\sqrt x}$. Under $y=4x$, the measure is $\sqrt\pi\,4^{-b}y^{b-1}\rho_{1/2}(y)\,dy$. Thus $Q_n(x)=4^{-n}P_n^{\rm Pr}(4x)$, where $P_n^{\rm Pr}$ is monic for the generalized Prudnikov weight $y^{b-1}\rho_{1/2}(y)$ of \cite[Section 3, Eq.~(3.1)]{YakubovichPrudnikov}. This is an exact known-family identification.
\end{remark}

\subsection{Determinacy and completeness}
\begin{theorem}\label{thm:determinate}
For fixed admissible parameters,
\begin{equation}\label{eq:moment-asymptotic}
 \mu_k\sim\frac{2\pi\Gamma(2k+2b)}{4^{2k+2b}}\sim
 2^{1-2b}\pi^{3/2}k^{2b-1/2}\left(\frac{k}{2e}\right)^{2k},\qquad
 k\mu_k^{-1/(2k)}\longrightarrow2e.
\end{equation}
The measure $d\mu=W(x)\,dx$ is Stieltjes and Hamburger determinate, and polynomials are dense in $L^p(\mu)$ for $1\le p<\infty$. Moreover, $\int e^{a\sqrt x}\,d\mu<\infty$ precisely for real $a<4$.
\end{theorem}
\begin{proof}
With $A=k+b+1/2$, the fixed-shift gamma-ratio asymptotics $\Gamma(A\pm d)/\Gamma(A)\sim A^{\pm d}$ give
\[
 \frac{\Gamma(A-d)\Gamma(A+d)}{\Gamma(A)^2}\longrightarrow1.
\]
Thus, by \eqref{eq:moments} and the duplication formula,
\begin{align*}
 \mu_k&\sim\frac{\sqrt\pi}{4^{k+b}}\Gamma(k+b)\Gamma(k+b+1/2)=\frac{2\pi\Gamma(2k+2b)}{4^{2k+2b}}.
\end{align*}
For fixed $b$, Stirling's formula in the shifted form
\[
 \Gamma(2k+2b)\sim\sqrt{2\pi}(2k)^{2k+2b-1/2}e^{-2k}
\]
gives the second equivalent in \eqref{eq:moment-asymptotic}. Taking inverse $2k$-th roots, the factors independent of $k$ and the fixed power of $k$ tend to one, while the last exponential factor gives $\mu_k^{-1/(2k)}\sim 2e/k$. This proves all of \eqref{eq:moment-asymptotic}. It follows that $\sum_{k\ge1}\mu_k^{-1/(2k)}=\infty$, by comparison with the harmonic series. Stieltjes determinacy follows from Carleman's theorem \cite[Theorem 4.3(ii)]{Schmudgen2017Moment}; see also the gamma-ratio setting in \cite[Section 3.1]{WolfsHypergeometricMoments}. The original Hamburger Carleman series, on the other hand, converges: replacing $k$ by $2k$ in the root asymptotic gives
\[
 \mu_{2k}^{-1/(2k)}=\big(\mu_{2k}^{-1/(4k)}\big)^2\sim e^2/k^2.
\]
This failure of a sufficient criterion does not imply indeterminacy. Here $\mu(\{0\})=0$ because $d\mu=W(x)\,dx$ on $(0,\infty)$. This no-atom-at-zero hypothesis, together with Stieltjes determinacy, gives Hamburger determinacy by \cite[Corollary 8.9]{Schmudgen2017Moment}. For density, consider the symmetric measure $d\sigma(t)=|t|W(t^2)\,dt$ on $\R$. Substituting $x=t^2$ on the positive half-line and using symmetry gives
\[
 \int_{\R}t^{2k}\,d\sigma(t)=2\int_0^\infty t^{2k+1}W(t^2)\,dt=\mu_k,
 \qquad \int_{\R}t^{2k+1}\,d\sigma(t)=0.
\]
The Hamburger Carleman series for $\sigma$ is therefore $\sum_{k\ge1}\mu_k^{-1/(2k)}$, which diverges. By the extended Carleman theorem \cite[Theorem 2.3]{deJeu2003Determinate}, polynomials are dense in $L^p(\sigma)$ for $1\le p<\infty$. For $f\in L^p(\mu)$, the even function $f(t^2)$ belongs to $L^p(\sigma)$, and
\[
 \int_{\R}|f(t^2)|^p\,d\sigma(t)=\int_0^\infty |f(x)|^p\,d\mu(x).
\]
The map $f(x)\mapsto f(t^2)$ is thus an isometry onto the even subspace (an even representative is determined by its values on $t>0$). If a polynomial $P(t)$ approximates $f(t^2)$, then its even part $[P(t)+P(-t)]/2$ has no greater $L^p(\sigma)$ error, by symmetry and the triangle inequality. Every even polynomial is of the form $P_*(t^2)$ for some polynomial $P_*$. The isometry therefore transfers polynomial approximation to $L^p(\mu)$. This proves density in \(L^p(\mu)\) for \(1\le p<\infty\), and in particular completeness in \(L^2(\mu)\). 

Finally, the tail $W(x)\sim\pi x^{b-1}e^{-4\sqrt x}$ implies that $e^{a\sqrt x}W(x)$ is integrable at infinity for $a<4$. At $a=4$ it is asymptotic to $\pi x^{b-1}$, whose integral diverges since $b>0$; for $a>4$ it grows exponentially in $\sqrt x$ up to a power. At the origin the extra exponential is bounded and the original measure is finite. This proves the sharp threshold.
\end{proof}

The moment-growth, determinacy and density arguments apply to $x^rW$ whenever $(\alpha+r,\nu)\in\DI$, and to $pW$ for a nonzero real polynomial $p\ge0$ on $(0,\infty)$: if its degree and leading coefficient are $\ell$ and $A>0$, then the tail is $A\pi x^{b+\ell-1}e^{-4\sqrt x}$ and the corresponding moment equivalent is $2A\pi\Gamma(2k+2b+2\ell)/4^{2k+2b+2\ell}$.

More generally, for a finite positive measure $\mu$ on $[0,\infty)$ with $C_a=\int e^{a\sqrt x}\,d\mu(x)<\infty$ for some $a>0$, the exponential series gives $x^k\le(2k)!e^{a\sqrt x}/a^{2k}$. Hence its moments satisfy $\mu_k\le C_a(2k)!/a^{2k}$. Stirling's formula shows that $\mu_k^{-1/(2k)}$ is bounded below by a positive constant times $1/k$ for large $k$ (with a zero moment giving a trivial finite-support case). The square-root Carleman condition follows, and the symmetric push-forward assigning equal mass to $\sqrt x$ and $-\sqrt x$, as in the proof above, gives the same density property.

By completeness, the orthonormal expansion and Parseval identity hold in $L^2$, without a claim of pointwise convergence. The cosine transform $\int\cos(z\sqrt x)\,d\mu(x)$ is holomorphic on $|\Im z|<4$: on each compact substrip its derivatives of fixed order $m$ are bounded by $x^{m/2}e^{a\sqrt x}$ for some $a<4$, and this is dominated by a constant times $e^{a'\sqrt x}$ with $a<a'<4$. In particular its Taylor series at zero is
\[
 \sum_{k=0}^\infty\frac{(-1)^k\mu_k}{(2k)!}z^{2k}.
\]
By \eqref{eq:momentratio}, the ratio of successive absolute terms for $z\ne0$ tends to $|z|^2/16$, since $R_k\sim k^2/4$. Thus its radius is exactly $4$, also in agreement with \eqref{eq:moment-asymptotic}. Along $z=ia$, $a\uparrow4$, the transform is the integral of $\cosh(a\sqrt x)$ and diverges by monotone convergence and the sharp exponential threshold. By contrast, the successive coefficient ratio in the ordinary moment generating series $\sum_{k\ge0}\mu_k z^k/k!$ is $R_k/(k+1)\to\infty$; its radius is zero.

\section{Composition orthogonality and finite constructions}\label{sec:composition}
\subsection{Exact domain of the composition transfer}
Following the composition method of \cite[Section 1, Proposition 1]{Yakubovich2021Composition}, define
\[
 \theta=tD_t\,t,\qquad (\theta f)(t)=t(tf(t))',\qquad
 \varphi_{\alpha,\nu}(t)=\frac1t\int_0^\infty e^{-x/t}x^\alpha\rho_{\nu+1}(x)\,dx.
\]
In particular, $\theta$ is not the Euler operator. The choice of this differential operator is explained by the kernel $g_x(t)=t^{-1}e^{-x/t}$: since $tg_x(t)=e^{-x/t}$, we have
\[
 \theta g_x(t)=tD_t(e^{-x/t})=\frac{x}{t}e^{-x/t}=xg_x(t).
\]
Thus, the application of $\theta$ in the auxiliary variable $t$ corresponds to multiplication by $x$ under the defining integral, provided differentiation is justified. We first determine the domain on which this construction is well defined.

\begin{lemma}\label{lem:kernel}
The defining integral for $\varphi_{\alpha,\nu}(t)$ is finite for every $t>0$ precisely on
\[
 \Dphi=\{(\alpha,\nu):\alpha>-1,\ \alpha+\nu+2>0\}.
\]
On this domain, it is smooth in $t>0$ and
\begin{align}
 \varphi_{\alpha,\nu}(t)&=\Gamma(\alpha+1)\Gamma(\alpha+\nu+2)t^{\alpha+\nu+1}
 U(\alpha+\nu+2,\nu+2,t),\label{eq:tricomi}\\
 F_k(t):=\theta^k\varphi_{\alpha,\nu}(t)&=\frac1t\int_0^\infty e^{-x/t}x^{\alpha+k}\rho_{\nu+1}(x)\,dx
 =\varphi_{\alpha+k,\nu}(t),\qquad k\in\N.\label{eq:Fk}
\end{align}
\end{lemma}
\begin{proof}
For fixed $t>0$, the factor $e^{-x/t}/t$ is bounded above and below by positive constants near zero. Hence the origin criterion from \eqref{eq:endpoints} is $\alpha+1+\min(\nu+1,0)>0$, including the logarithmic case. This is equivalent to the two inequalities defining $\Dphi$. The tail is integrable for all real orders and powers. To evaluate the kernel on $\Dphi$, insert \eqref{eq:rho} for $\rho_{\nu+1}$ and use Tonelli:
\begin{align*}
 \varphi_{\alpha,\nu}(t)
 &=\frac1t\int_0^\infty y^\nu e^{-y}
   \left(\int_0^\infty x^\alpha e^{-x(1/t+1/y)}\,dx\right)dy\\
 &=\frac{\Gamma(\alpha+1)}{t}\int_0^\infty
   y^\nu e^{-y}\left(\frac{ty}{t+y}\right)^{\alpha+1}dy=\Gamma(\alpha+1)t^\alpha\int_0^\infty
   y^{\alpha+\nu+1}(t+y)^{-\alpha-1}e^{-y}\,dy.
\end{align*}
The inner gamma integral is valid because $\alpha>-1$. Putting $y=tu$ in the last integral gives
\[
 \varphi_{\alpha,\nu}(t)=\Gamma(\alpha+1)t^{\alpha+\nu+1}
 \int_0^\infty u^{\alpha+\nu+1}(1+u)^{-\alpha-1}e^{-tu}\,du.
\]
This is the Tricomi integral \cite[Eq.~13.4.4]{DLMF} with first parameter $\alpha+\nu+2>0$ and second parameter $\nu+2$, proving \eqref{eq:tricomi}.

On a compact interval $0<t_0\le t\le t_1$, each derivative of $t^{-1}e^{-x/t}$ is bounded by a constant times a polynomial in $x$ times $e^{-x/t_1}$. Multiplication by $x^\alpha\rho_{\nu+1}(x)$ gives integrable majorants by similar endpoint criterion, so the kernel is smooth. Since $(\theta g_x)(t)=xg_x(t)$, dominated differentiation gives
\[
 \theta\varphi_{\alpha,\nu}(t)=\int_0^\infty x^{\alpha+1}\rho_{\nu+1}(x)g_x(t)\,dx.
\]
The same argument applies after increasing $\alpha$ by any nonnegative integer, since the defining inequalities of $\Dphi$ are preserved. Induction proves \eqref{eq:Fk}.
\end{proof}

\begin{theorem}\label{thm:composition}
For every $(\alpha,\nu)\in\DI$ and real polynomials $p,q$,
\begin{equation}\label{eq:transfer}
 \int_0^\infty p(\theta)q(\theta)\{\varphi_{\alpha,\nu}(t)\}t^\nu e^{-t}\,dt
 =\int_0^\infty p(x)q(x)W_{\alpha,\nu}(x)\,dx.
\end{equation}
Both sides converge absolutely. The domain $\DI$ is maximal for this finite identity for all polynomial pairs. In particular, for $p=Q_n,q=Q_m$ the right-hand side equals $h_n\delta_{nm}$.
\end{theorem}
\begin{proof}
The scalar domain is contained in $\Dphi$. By \eqref{eq:Fk} and linearity, composition of the two polynomial differential operators gives
\[
 p(\theta)q(\theta)\{\varphi_{\alpha,\nu}(t)\}
 =(pq)(\theta)\{\varphi_{\alpha,\nu}(t)\}
 =\frac1t\int_0^\infty e^{-x/t}p(x)q(x)x^\alpha\rho_{\nu+1}(x)\,dx.
\]
In particular, this is not the product of two transformed functions. To justify integration in the auxiliary variable $t$, apply Tonelli to the absolute double integral:
\begin{align*}
 &\int_0^\infty\int_0^\infty
 |p(x)q(x)|x^\alpha\rho_{\nu+1}(x)t^{\nu-1}e^{-t-x/t}\,dx\,dt\\
 &\quad=\int_0^\infty |p(x)q(x)|x^\alpha\rho_{\nu+1}(x)
 \left(\int_0^\infty t^{\nu-1}e^{-t-x/t}\,dt\right)dx=\int_0^\infty |p(x)q(x)|W(x)\,dx<\infty,
\end{align*}
where the last equality uses \eqref{eq:rho} and finiteness follows from the polynomial moments on $\DI$. Fubini now gives \eqref{eq:transfer}, with absolute convergence of the auxiliary integral (LHS of \eqref{eq:transfer}) as well.

To establish maximality, suppose first that
$(\alpha,\nu)\in\Dphi\setminus\DI$.
Then $\varphi_{\alpha,\nu}(t)$ is well defined
for every $t>0$. However, taking $p=q=1$
and applying Tonelli's theorem gives
\[
 \int_0^\infty \varphi_{\alpha,\nu}(t)
 t^\nu e^{-t}\,dt
 =\int_0^\infty W_{\alpha,\nu}(x)\,dx
 =\infty,
\]
where the last equality follows from
Proposition~\ref{prop:domains}.
Thus, the composition identity fails to be finite
even for constant polynomials. If $(\alpha,\nu)\notin\Dphi$, the defining
integral for $\varphi_{\alpha,\nu}(t)$ itself
diverges by Lemma~\ref{lem:kernel}.
Since $\DI\subseteq\Dphi$, these two cases
exhaust all parameter pairs outside $\DI$.
Hence $\DI$ is the maximal domain on which
the composition identity holds with finite
integrals for every pair of polynomials $p,q$.
\end{proof}

The domain of the classical Laguerre inner product is different: the auxiliary density $t^\nu e^{-t}$ has finite mass precisely for $\nu>-1$. Consequently its classical norm-based finite projection uses
\[
 \DII=\DI\cap\{\nu>-1\}=\{\nu>-1,\ \alpha>-1,\ \alpha+\nu>-1\}.
\]
We have $\DII\subsetneq\DI\subsetneq\Dphi$. These domains distinguish classical Laguerre orthogonality, convergence of the composition pairing and existence of the kernel, respectively. The auxiliary density may thus have infinite mass in Theorem~\ref{thm:composition}; only the combined integrand is required to be integrable. At $\alpha=0$, the kernel exists for $\nu>-2$ and the transfer holds for $\nu>-1$. Here \eqref{eq:tricomi} reduces to $\Gamma(\nu+2)t^{\nu+1}e^t\Gamma(-\nu-1,t)$ by the standard incomplete-gamma identity \cite[Eq.~13.6.6]{DLMF}.

\subsection{Finite moment and Laguerre constructions}
Write $Q_n(x)=\sum_{k=0}^n q_{n,k}x^k$, $q_{n,n}=1$. The standard moment construction uses $\mathbf H_n=(\mu_{i+j})_{0\le i,j<n}$, $\mathbf m_n=(\mu_n,\ldots,\mu_{2n-1})^T$ and
\begin{equation}\label{eq:hankel-system}
 \mathbf H_n(q_{n,0},\ldots,q_{n,n-1})^T=-\mathbf m_n,\qquad
 Q_n(x)=\frac{1}{\Delta_n}
 \begin{vmatrix}
 \mu_0&\mu_1&\cdots&\mu_n\\
 \vdots&\vdots&&\vdots\\
 \mu_{n-1}&\mu_n&\cdots&\mu_{2n-1}\\
 1&x&\cdots&x^n
 \end{vmatrix}.
\end{equation}
Indeed, the $n$ orthogonality conditions read $\sum_{k=0}^{n-1}q_{n,k}\mu_{i+k}=-\mu_{i+n}$, $0\le i<n$, after using $q_{n,n}=1$. Here $n\ge1$, $\Delta_n>0$, and the entries are given by \eqref{eq:moments}. Cramer's rule and \eqref{eq:recurrence} recover all coefficients, norms and recurrence coefficients (see \cite{Gautschi2004}). In particular $\beta_n=q_{n,n-1}-q_{n+1,n}$ with the first coefficient interpreted as zero at $n=0$.

For $k,j\in\N$, put $s_k=k+\alpha+1$ and define
\begin{equation}\label{eq:mixed-moments}
 M_{k,j}=\int_0^\infty x^{k+\alpha}\rho_{\nu+1}(x)\rho_{\nu+j}(x)\,dx
 =\mu_k\frac{(s_k+2\nu+1)_j(s_k+\nu)_j}{(2s_k+2\nu+1)_j}.
\end{equation}
All such moments exist on $\DI$ by \eqref{eq:product-domain}: increasing $\nu$ to $\nu+j$ in one factor cannot decrease the origin power. Applying \eqref{eq:general-mellin} with $s=s_k$ and the orders $(\nu+1,\nu+j)$ gives
\[
 M_{k,j}=\frac{\Gamma(s_k)\Gamma(s_k+\nu+1)\Gamma(s_k+\nu+j)
 \Gamma(s_k+2\nu+1+j)}{\Gamma(2s_k+2\nu+1+j)}.
\]
Since $M_{k,0}=\mu_k$, division by the $j=0$ specialization yields \eqref{eq:mixed-moments}. These moments also describe the auxiliary pairings directly: Tonelli and \eqref{eq:Fk} give
\[
 \int_0^\infty t^{\nu+j}e^{-t}F_k(t)\,dt=M_{k,j}.
\]

The fixed-$x$ Laguerre integral, often used in finite composition constructions (cf. \cite{YakubovichPrudnikov,prudnikov1986vol2}), is valid for arbitrary real order even when the corresponding classical Laguerre measure is not finite:
\begin{equation}\label{eq:laguerre-kernel}
 \int_0^\infty t^{\lambda+m-1}e^{-t-x/t}L_m^\lambda(t)\,dt
 =\frac{(-1)^m x^m}{m!}\rho_\lambda(x),\qquad x>0,\ m\in\N.
\end{equation}
Here, $L_m^\lambda$ is the polynomial defined by the finite generalized binomial series, equivalently by the algebraic Rodrigues identity $m!L_m^\lambda(t)=t^{-\lambda}e^t D_t^m(e^{-t}t^{\lambda+m})$ on $t>0$; no classical orthogonality is invoked for $\lambda\le-1$. Substitution of Rodrigues gives
\begin{align*}
 &\int_0^\infty t^{\lambda+m-1}e^{-t-x/t}L_m^\lambda(t)\,dt=\frac1{m!}\int_0^\infty t^{m-1}e^{-x/t}D_t^m(e^{-t}t^{\lambda+m})\,dt\\
 &\quad=\frac{(-1)^m}{m!}\int_0^\infty e^{-t}t^{\lambda+m}
 D_t^m(t^{m-1}e^{-x/t})\,dt.
\end{align*}
The last equality follows by integration by parts $m$ times. Each boundary product is a finite sum of real powers of $t$ multiplied by $e^{-t-x/t}$ (with coefficients depending on the fixed $x>0$); hence it vanishes at both endpoints for all real $\lambda$. All integrals in these operations converge absolutely for the same reason. The required derivative identity is
\[
 D_t^m(t^{m-1}e^{-x/t})=x^m t^{-m-1}e^{-x/t}.
\]
For $m=0$ this is immediate. If the identity holds at $m$, Leibniz' rule gives
\begin{align*}
 D_t^{m+1}(t^me^{-x/t})
 &= (tD_t+m+1)D_t^m(t^{m-1}e^{-x/t})\\
 &= (tD_t+m+1)(x^mt^{-m-1}e^{-x/t})= x^{m+1}t^{-m-2}e^{-x/t}.
\end{align*}
Substituting this identity into the last integral reduces it to $(-1)^mx^m/m!$ times the defining integral of $\rho_\lambda(x)$, proving \eqref{eq:laguerre-kernel}.

\begin{proposition}\label{prop:finite-collapse}
For $k,m\in\N$ and $(\alpha,\nu)\in\DI$,
\begin{equation*}
 J_{k,m}:=\int_0^\infty t^{\nu+m}e^{-t} L_m^\nu(t)F_k(t)\,dt
 =\frac{(-1)^m}{m!}\mu_{k+m}.
\end{equation*}
The finite coefficient matrix is $D_n^{\rm Lag}\mathbf H_n$, where $D_n^{\rm Lag}=\diag((-1)^m/m!)_{m=0}^{n-1}$ and its row $m$, column $k$ entry is $J_{k,m}$. Its determinant is $(-1)^{n(n-1)/2}\Delta_n/\prod_{m=0}^{n-1}m!$ and is nonzero. On $\DII$, the same matrix is obtained by classical finite Laguerre pairings. Every admissible scalar sequence has such a classical construction at the canonical parameters
\begin{equation}\label{eq:canonical-representative}
 (\alpha_*,\nu_*)=(b-\delta-1/2,\delta-1/2)\in\DII.
\end{equation}
\end{proposition}
\begin{proof}
First consider the direct construction on $\DI$. The finite polynomial expansion of $t^mL_m^\nu(t)$ implies $|t^mL_m^\nu(t)|\le K\sum_{\ell=0}^m t^{m+\ell}$ for a finite constant $K$ depending on $m,\nu$. Upon inserting \eqref{eq:Fk}, Tonelli therefore bounds the absolute double integral by
\begin{align*}
 &K\sum_{\ell=0}^m\int_0^\infty x^{\alpha+k}\rho_{\nu+1}(x)
 \left(\int_0^\infty t^{\nu+m+\ell-1}e^{-t-x/t}\,dt\right)dx=K\sum_{\ell=0}^m M_{k,m+\ell}<\infty.
\end{align*}
Fubini and \eqref{eq:laguerre-kernel} with $\lambda=\nu$ now give
\begin{align*}
 J_{k,m}&=\int_0^\infty x^{\alpha+k}\rho_{\nu+1}(x)
 \left(\int_0^\infty t^{\nu+m-1}e^{-t-x/t}L_m^\nu(t)\,dt\right)dx\\
 &=\frac{(-1)^m}{m!}\int_0^\infty x^{\alpha+k+m}\rho_{\nu+1}(x)\rho_\nu(x)\,dx
 =\frac{(-1)^m}{m!}\mu_{k+m}.
\end{align*}
In row $m$, column $k$, the entry of $D_n^{\rm Lag}\mathbf H_n$ is exactly $(-1)^m\mu_{k+m}/m!$. Its determinant is the product of $\Delta_n$ and the diagonal entries of $D_n^{\rm Lag}$, giving the stated nonzero value since $\sum_{m=0}^{n-1}m=n(n-1)/2$. In particular,
\[
 \sum_{k=0}^n q_{n,k}J_{k,m}
 =\frac{(-1)^m}{m!}\sum_{k=0}^n q_{n,k}\mu_{k+m},\qquad m<n,
\]
so the direct coefficient equations are precisely the row-scaled moment system \eqref{eq:hankel-system}.

For the classical projection, suppose $(\alpha,\nu)\in\DII$. Let $N_r=\Gamma(r+\nu+1)/r!$ be the usual Laguerre norm, and define
\begin{align*}
 \ell_{k,r}&=N_r^{-1}\int_0^\infty t^\nu e^{-t}L_r^\nu(t)F_k(t)\,dt,\\
 D_{m,r}^{\rm pair}&=\int_0^\infty t^{\nu+m}e^{-t}L_m^\nu(t)L_r^\nu(t)\,dt.
\end{align*}
The finite Laguerre series is
\[
 L_r^\nu(t)=\sum_{j=0}^r
 \frac{(-1)^j\Gamma(r+\nu+1)}{\Gamma(\nu+j+1)(r-j)!j!}\,t^j.
\]
Using the auxiliary moment pairing just established and dividing by $N_r$, we obtain
\[
 \ell_{k,r}=\sum_{j=0}^r
 \frac{(-1)^jr!}{\Gamma(\nu+j+1)(r-j)!j!}\,M_{k,j}.
\]
All pairings are absolute by \eqref{eq:mixed-moments}. Substituting that moment formula and using $(-r)_j=(-1)^jr!/(r-j)!$ yields the terminating series
\begin{equation*}
 \ell_{k,r}=\frac{\mu_k}{\Gamma(\nu+1)}\,
 {}_3F_2\left(\begin{matrix}-r,s_k+2\nu+1,s_k+\nu\\ \nu+1,2s_k+2\nu+1\end{matrix};1\right).
\end{equation*}
For the dual coefficients, Rodrigues' formula gives, for any nonnegative integer $M$,
\begin{align*}
 \int_0^\infty t^{\nu+M}e^{-t}L_r^\nu(t)\,dt
 &=\frac1{r!}\int_0^\infty t^M D_t^r(e^{-t}t^{\nu+r})\,dt=\frac{(-1)^r}{r!}\int_0^\infty (D_t^rt^M)e^{-t}t^{\nu+r}\,dt.
\end{align*}
The boundary products at zero are $O(t^{M+\nu+1})$ whenever nonzero, and vanish because $\nu>-1$; at infinity the exponential gives decay. The last integral is zero for $M<r$, and equals $(-1)^r\binom Mr\Gamma(\nu+M+1)$ for $M\ge r$. Expanding $L_m^\nu$ in $D_{m,r}^{\rm pair}$ and applying this pairing with $M=m+\ell$ gives, for $r\le2m$,
\begin{align*}
 D_{m,r}^{\rm pair}={}&(-1)^r\Gamma(m+\nu+1)
 \sum_{\ell=\max(0,r-m)}^m
 \frac{(-1)^\ell}{\ell!(m-\ell)!}\binom{m+\ell}{r}
 \frac{\Gamma(\nu+m+\ell+1)}{\Gamma(\nu+\ell+1)}.
\end{align*}
Since $t^mL_m^\nu(t)$ has degree $2m$, classical Laguerre orthogonality gives $D_{m,r}^{\rm pair}=0$ for $r>2m$. Its exact finite expansion is
\[
 t^mL_m^\nu(t)=\sum_{r=0}^{2m}\frac{D_{m,r}^{\rm pair}}{N_r}L_r^\nu(t).
\]
Multiplying this polynomial identity by $t^\nu e^{-t}F_k(t)$ and integrating termwise gives
\begin{align*}
 J_{k,m}&=\sum_{r=0}^{2m}\frac{D_{m,r}^{\rm pair}}{N_r}
 \int_0^\infty t^\nu e^{-t}L_r^\nu(t)F_k(t)\,dt=\sum_{r=0}^{2m}\ell_{k,r}D_{m,r}^{\rm pair}.
\end{align*}
Thus, the finite classical construction gives the same assembled matrix as the direct collapse. In particular, no infinite Fourier--Laguerre
expansion of $F_k$ in $L^2$ is required.

Finally, the canonical representative \eqref{eq:canonical-representative} corresponds to replacing $d$ by $\delta=|d|$ at fixed $b$. It is the original parameter pair if $d\ge0$ and its reflection otherwise. Since $b>0$ and $\delta<b+1/2$ by \eqref{eq:canonical},
\[
 \nu_*\ge-1/2>-1,\qquad \alpha_*=b-\delta-1/2>-1,
 \qquad \alpha_*+\nu_*=b-1>-1.
\]
Hence $(\alpha_*,\nu_*)\in\DII$. The scalar weight and moments at the canonical parameters are exactly the original ones by reflection. Substituting $(\alpha_*,\nu_*)$ into the classical finite construction therefore gives the same assembled matrix $D_n^{\rm Lag}\mathbf H_n$ and, by uniqueness of the moment system, the same monic polynomials on all of $\DI$.
\end{proof}

\begin{remark}
Reflection preserves the scalar bilinear form and the assembled direct matrix, but not generally the composition kernel, the auxiliary density or the individual Laguerre pairings. For example, put $A=b+1/2-d=\alpha+1$, $C=b+1=\alpha+\nu+2$. Taylor's formula $e^{-x/t}=1-x/t+O(x^2/t^2)$ for $x\ge0$ and the single-factor moments from \eqref{eq:rho} give
\begin{align*}
 t\varphi_{\alpha,\nu}(t)
 &=\Gamma(A)\Gamma(C)-t^{-1}\Gamma(A+1)\Gamma(C+1)+O(t^{-2})=\Gamma(A)\Gamma(C)\left[1-AC/t+O(t^{-2})\right].
\end{align*}
The remainder is controlled by the finite moment of order two of $x^\alpha\rho_{\nu+1}(x)$. Under reflection, $C$ remains fixed, whereas $A$ becomes $b+1/2+d$. Equality of the reflected kernels would force equality of the leading factors and then equality of the normalized coefficients of $t^{-1}$, so $d=0$. Moreover, the combined density $t^\nu e^{-t}\varphi_{\alpha,\nu}(t)$ is asymptotic to $\Gamma(A)\Gamma(C)t^{d-3/2}e^{-t}$. Reflection reverses $d$, so this density is also invariant only at $d=0$. For $j\ge1$, \eqref{eq:mixed-moments} has factor $(k+b+1/2+d)_j$, strictly increasing in signed $d$ with other factors (apart from the even $\mu_k$) fixed. These mixed moments are not invariant away from $d=0$.
\end{remark}

\section{Comparative zeros and parameter dependence}\label{sec:zeros}
\subsection{Ratio monotonicity}
For $x>0$, write $r_\lambda(x)=\rho_{\lambda+1}(x)/\rho_\lambda(x)$. More generally, let $R_{\lambda,h}(x)=\rho_{\lambda+h}(x)/\rho_\lambda(x)$ for $h>0$. The following strict ratio estimates are convenient for comparing the scalar measures in upcoming results. They follow from classical Macdonald identities and positive integrals; related Bessel quotient and order comparisons are given in \cite{YangZheng2017}. Monotonicity, convexity and Turán-type inequalities for
modified Bessel functions have been extensively investigated;
see, for example, \cite{Baricz2015, BariczPonnusamyVuorinen2011}.
The following lemma collects and establishes the ratio
properties needed for our comparison of orthogonality weights.

\begin{lemma}\label{lem:ratios}
For all real $\lambda$, $h>0$ and $x>0$,
\begin{equation}\label{eq:ratio-slopes}
 R_{\lambda,h}'(x)>0,\qquad (R_{\lambda,h}(x)/x^h)'<0,\qquad
 0<x\partial_x\log R_{\lambda,h}(x)<h.
\end{equation}
In particular, $r_\lambda'(x)=\rho_{\lambda+1}(x)\rho_{\lambda-1}(x)/\rho_\lambda^2(x)-1>0$ and $r_\lambda(x) r_{-\lambda-1}(x)=x$.
Moreover, $r_\nu(x)/\sqrt x$ strictly decreases when $d>0$, strictly increases when $d<0$, and equals $1$ when $d=0$. For fixed $x>0$, $r_\lambda(x)$ is strictly increasing in $\lambda$.
\end{lemma}
\begin{proof}
We first consider the ratios $R_{\lambda,h}$. For each real $\lambda$ and $x>0$, the integral representation \eqref{eq:rho} defines the probability density
\[
p_{\lambda,x}(t)= \frac{t^{\lambda-1}e^{-t-x/t}}{\rho_\lambda(x)},\qquad t>0.
\]
Write $T$ for a random variable with this density. Then, for any integrable function \(f\),
\begin{align}\label{eq:def expectation}
\mathbb E[f(T)]
=
\frac1{\rho_\lambda(x)}
\int_0^\infty f(t)t^{\lambda-1}e^{-t-x/t}\,dt.
\end{align}
All powers of $T$, including negative ones, have finite expectation. On compact intervals of positive $x$ and bounded orders, powers of $t,t^{-1}$ and $|\log t|$ can be absorbed into integrable majorants with the two exponential factors. In particular, differentiation of the integrals with respect to $x$ and $\lambda$ is justified. Now, the differentiation of the integral \eqref{eq:def expectation} gives
\begin{align}\label{eq:derivative of expentation}
 \partial_x\mathbb E [f(T)]&=-\mathbb E[f(T)T^{-1}]
       +\mathbb E [f(T)]\mathbb E [T^{-1}]
       =-\Cov(f(T),T^{-1}), \nonumber\\
 \partial_\lambda\mathbb E [f(T)]&=\mathbb E[f(T)\log T]
       -\mathbb E f(T)\mathbb E[\log T]
       =\Cov(f(T),\log T).
\end{align}
Let \(T'\) be an independent copy of \(T\). Then, the identity
\begin{align}\label{eq:independent-copy identity}
 2\Cov(f(T),g(T))=\mathbb E[(f(T)-f(T'))(g(T)-g(T'))]
 \end{align}
follows by expanding the product. It gives a strictly positive covariance for two strictly increasing functions, and a strictly negative covariance when one is strictly increasing and the other strictly decreasing: the density has full support, so the product has the indicated strict sign off $T=T'$. By the definition of the density,
\[
 R_{\lambda,h}(x)=\mathbb E [T^h],\qquad
 R_{\lambda,h}'(x)=-\Cov(T^h,T^{-1})>0,
\]
since $h>0$. Order reflection of $\rho$ gives
\begin{align}\label{eq:R' negative}
 \frac{R_{\lambda,h}(x)}{x^h}
 =\frac{\rho_{-\lambda-h}(x)}{\rho_{-\lambda}(x)}
 =\frac{1}{R_{-\lambda-h,h}(x)} ~\Longrightarrow \left(\frac{R_{\lambda,h}(x)}{x^h}\right)'
=
-\frac{R_{-\lambda-h,h}'(x)}
{R_{-\lambda-h,h}(x)^2}
\end{align}
The right-hand side is strictly negative by the result just proved. Expanding the derivative $(R_{\lambda,h}(x)x^{-h})'$ gives $x^{-h}R_{\lambda,h}'(x)
-hx^{-h-1}R_{\lambda,h}(x)<0$. Now, positivity of $R_{\lambda,h}(x)$ allows us to express the two strict derivative signs as $x\partial_x\log R_{\lambda,h}(x)>0$ and $x\partial_x\log R_{\lambda,h}(x)-h<0$, proving \eqref{eq:ratio-slopes}.
For $h=1$, the covariance formula reduces to
\[
 r_\lambda'(x)=\mathbb E [T]\,\mathbb E [T^{-1}]-1
 =\frac{\rho_{\lambda+1}(x)\rho_{\lambda-1}(x)}{\rho_\lambda^2(x)}-1>0.
\]
This proves the strict Tur\'an inequality, while the reflection formula with $h=1$ gives $r_\lambda(x) r_{-\lambda-1}(x)=x$ using the first part of \eqref{eq:R' negative}. The derivative formula \eqref{eq:derivative of expentation} with $f(t)=t$ gives $\partial_\lambda r_\lambda(x)=\Cov(T,\log T)>0$. Hence, $r_\lambda(x)$ is strictly increasing in $\lambda$.

For the refined ratio $r_\nu(x)/\sqrt x$, use the integral $K_a(z)=\int_0^\infty e^{-z\cosh t}\cosh(at)\,dt$ for real order $a$ and $z>0$. If $a>c\ge0$, then
\[
 \frac{d}{dt}\log\frac{\cosh(at)}{\cosh(ct)}
 =a\tanh(at)-c\tanh(ct)>0\qquad(t>0).
\]
Here, the strict inequality follows from the monotonicity of $a\tanh(at)$ in nonnegative $a$ for fixed $t>0$. With respect to the probability density $e^{-z\cosh t}\cosh(ct)/K_c(z)$ (consider $T$ now has this latter density), it can easily be shown that the ratio $K_a(z)/K_c(z)$ is the expectation of $\cosh(at)/\cosh(ct)$. Differentiating this integral as above using \eqref{eq:derivative of expentation} gives
\[
 \frac{d}{dz}\frac{K_a(z)}{K_c(z)}
 =-\Cov\left(\frac{\cosh(aT)}{\cosh(cT)},\cosh T\right)<0,
\]
Both functions in the covariance strictly increase.
Consequently, the ratio $K_a(z)/K_c(z)$ strictly
decreases with respect to $z$ whenever $a>c\ge0$. Compact positive $z$ intervals give super-exponential decay at infinity, which dominates the hyperbolic factors arising from differentiation. Since $K_a(z)=K_{-a}(z)$, we get
\[
 \frac{r_\nu(x)}{\sqrt x}
 =\frac{K_{|\nu+1|}(2\sqrt x)}{K_{|\nu|}(2\sqrt x)}.
\]
The difference of the absolute orders has the sign of $d$, because $|\nu+1|^2-|\nu|^2=2\nu+1=2d$. For $d>0$ the quotient therefore strictly decreases with $z=2\sqrt x$ and hence with $x$. For $d<0$ its reciprocal strictly decreases, so the quotient strictly increases. For $d=0$ the orders coincide and the quotient is identically one.
\end{proof}

We write $z_{n,j}(u)$ for the ordered zeros of $p_n^u$, $1\le j\le n$. We will use a single comparison principle for all the weight pairs. The classical monotonicity theorem of Markov is recalled with its strict unbounded-support argument (cf. \cite[Section 6.12]{Szego1975}).

\begin{lemma}\label{lem:markov}
Let $u,v$ be positive almost everywhere on $(0,\infty)$ with all nonnegative moments finite. If $v(x)/u(x)$ has a strictly increasing representative on $(0,\infty)$, then $z_{n,j}(u)<z_{n,j}(v)$ for all $n\ge1$, $j\le n$. For a strictly decreasing representative the inequalities reverse.
\end{lemma}
\begin{proof}
Consider $w_s(x)=(1-s)u(x)+sv(x)$, $0\le s\le1$. The purpose of this is: instead of directly comparing the zeros of two different polynomial families, we investigate how each zero moves as \(s\) increases from \(0\) to \(1\). At the endpoints, $z_{n,j}(0)=z_{n,j}(u)$ and $z_{n,j}(1)=z_{n,j}(v)$. If we can establish $z_{n,j}'(s)>0,
~ 0<s<1,$
then the desired zero comparison follows. All moment matrices of $w_s$ are affine in $s$ and positive definite, including at the endpoints. The moment system corresponding to its monic orthogonal polynomials therefore gives coefficients continuous on $[0,1]$ and differentiable in the interior. The zeros are positive and simple for each $s$, so the ordered zeros also vary continuously on $[0,1]$ and differentiably in its interior, by the implicit function theorem.

Fix one such zero $z=z(s)$ of $p=p_n(\cdot;s)$ and put $L(x)=p(x)/(x-z)$, a monic polynomial of degree $n-1$. Let $S(x,s)=\partial_s\log w_s(x)$ (defined almost everywhere), then $\partial_sw_s(x) = S(x,s)w_s(x)$. Next, orthogonality of $p(x)$ gives $\int_0^\infty p(x)L(x)w_s(x)\,dx=0$ and differentiation of this integral yields
\begin{align*}
 0&=\int_0^\infty(\partial_s p)(x)L(x)w_s(x)\,dx\\
       &\quad +\int_0^\infty p(x)(\partial_s L)(x)w_s(x)\,dx\\
       &\quad +\int_0^\infty p(x)L(x)S(x,s)w_s(x)\,dx.
\end{align*}

Since $\partial_s L$ has degree at most $n-1$, the middle term is zero. From $p(x)=(x-z)L(x)$ we have
\[
 (\partial_s p)(x)=-z'L(x)+(x-z)(\partial_s L)(x).
\]
The term containing $(x-z)(\partial_s L)(x)$ in the first integral also vanishes, because $(x-z)L(x)=p(x)$ and $\int p(x)(\partial_s L)(x)w_s(x)=0$. Consequently,
\[
 z'\int_0^\infty L^2(x)w_s(x)\,dx
 =\int_0^\infty(x-z)L^2(x) S(x,s) w_s(x)\,dx.
\]
Since $ \int_0^\infty(x-z)L^2(x)w_s(x)\,dx
 =\int_0^\infty p(x)L(x)w_s(x)\,dx=0,$
subtracting the constant $S(z)$ does not change
the numerator. This gives
\begin{equation}\label{eq:zero-variation}
 z'=\frac{\int_0^\infty (x-z)L^2(x)(S(x)-S(z))w_s(x)\,dx}{\int_0^\infty L^2(x)w_s(x)\,dx}.
\end{equation}
A simple calculation shows that $S(x,s)=(v(x)/u(x)-1)/(1-s+s v(x)/u(x))$. Using a monotone representative (including $x=z$) $r$ of $v(x)/u(x)$, for fixed \(s\in(0,1)\), define $g_s(r)=\frac{r-1}{1-s+sr},
~ r>0$. This agrees with the logarithmic derivative $S$ almost everywhere. For $0<s<1$, the function $g_s(r)$ is bounded between $-1/(1-s)$ and $1/s$ and is strictly increasing, since its derivative with respect to the positive ratio is $(1-s+s r)^{-2}$. Thus, if $v(x)/u(x)$ strictly increases, $(x-z)(S(x)-S(z))$ is positive for $x\ne z$; it is negative for a strictly decreasing ratio. The integrals in \eqref{eq:zero-variation} are absolutely convergent by the polynomial moment assumptions and the boundedness of $S$ at fixed interior $s$. Since $w_s(x)>0$ almost everywhere and $L$ has only finitely many zeros ($L^2(x) \ge 0$), the sign of the numerator and denominator integrals is strictly positive. Therefore, $z'(s)>0,
~ 0<s<1$. Thus, the strict monotonicity on the interior, together with continuity at $s=0,1$, gives the stated endpoint comparison. The argument is analogous when \(v/u\) is strictly decreasing.
\end{proof}

The behaviour of zeros under canonical modifications
of orthogonality measures has also been investigated
in \cite{HuertasMarcellanRafaeli2012,SilvaRangaVazquez2005}.

\begin{lemma}[Christoffel comparison]\label{lem:christoffel}
For a positive $u$ with all nonnegative moments finite, and $m=1,2$, the zeros of $p_n^{x^m u}$ lie strictly to the right of the corresponding zeros of $p_n^u$ and strictly within the gaps between consecutive zeros of $p_{n+1}^u$. In particular, if $v$ is another positive weight
with all nonnegative moments finite, $v(x)/u(x)$
increases strictly, and $v(x)/(x^m u(x))$ decreases
strictly or is constant, then, for $n\ge1$,
\begin{align}
 z_{n,j}(u)&<z_{n,j}(v)<z_{n,j+1}(u) &&(j<n),\label{eq:same-gap}\\
 z_{n,n}(u)&<z_{n,n}(v),\nonumber\\
 z_{n+1,j}(u)&<z_{n,j}(v)<z_{n+1,j+1}(u) &&(j\le n).\label{eq:mixed-gap}
\end{align}
\end{lemma}
\begin{proof}
The strict rightward ordering relative to $p_n^u$ follows immediately from Lemma~\ref{lem:markov}, since $x^m$ strictly increases on $(0,\infty)$, i.e., $z_{n,j}(u)<z_{n,j}(x^mu),
~ m=1,2$.
To prove the gap assertion, write $p_n=p_n^u$ and first consider $m=1$. Note that the measure $xu$ is the Christoffel transform of the measure $u$. Hence,
the classical Christoffel formula gives
\[
 xp_n^{xu}(x)=p_{n+1}(x)-\frac{p_{n+1}(0)}{p_n(0)}p_n(x).
\]
Both values at zero are nonzero, since all the zeros are strictly positive. For $m=2$, the monic polynomial $x^2p_n^{x^2u}(x)$ has degree $n+2$ and is orthogonal with respect to $u$ to every polynomial of degree below $n$. Hence, it is of the form
\[
 x^2p_n^{x^2u}(x)=p_{n+2}(x)+c_np_{n+1}(x)+d_np_n(x)
\]
with constants $c_n,d_n$. Using the three-term recurrence for $p_{n+1}$, we may rewrite this as
\[
 x^2p_n^{x^2u}(x)=(x-A)p_{n+1}(x)+Bp_n(x),
\]
where $A=\beta_{n+1}^u-c_n$ and $B=d_n-\gamma_{n+1}^u$. We claim that $B\ne0$. If $B=0$, the double zero at the origin on the left would first give $A=0$, since $p_{n+1}(0)\ne0$. The derivative at the origin of the right side would then equal $p_{n+1}(0)\ne0$, contradicting that double zero.

Write $y_j=z_{n+1,j}(u)$, $1\le j\le n+1$. The preceding two identities give
\[
 p_n^{xu}(y_j)=-\frac{p_{n+1}(0)}{p_n(0)}\frac{p_n(y_j)}{y_j},\qquad
 p_n^{x^2u}(y_j)=B\frac{p_n(y_j)}{y_j^2}.
\]
These, in turn, imply
\begin{align*}
&p_n^{xu}(y_j)p_n^{xu}(y_{j+1})=
\frac{p_{n+1}(0)^2}
{y_jy_{j+1}p_n(0)^2}
p_n(y_j)p_n(y_{j+1})<0,\\
&p_n^{x^2u}(y_j)p_n^{x^2u}(y_{j+1})=
\frac{B^2}{y_j^2y_{j+1}^2}
p_n(y_j)p_n(y_{j+1})<0.
\end{align*}
The denominators are positive, the factors independent of $j$ are nonzero, and the values $p_n(y_j)$ are nonzero with alternating signs by ordinary consecutive-degree interlacing. Thus, in each case, there is at least one zero of the modified polynomial in each of the $n$ intervals $(y_j,y_{j+1})$. Since its degree is $n$, there is exactly one zero in each such gap. In particular,
\[
 y_j<z_{n,j}(x^mu)<y_{j+1}\qquad(j\le n).
\]

Under the additional hypotheses on $v$, Lemma~\ref{lem:markov} applied first to $u,v$ and then to $x^mu,v$ gives
\[
 z_{n,j}(u)<z_{n,j}(v)\le z_{n,j}(x^m u).
\]
The last comparison is strict if $v(x)/(x^mu(x))$ strictly decreases, and is equality if the weights are proportional. Combining these comparisons with ordinary interlacing and the gap assertion just proved gives, for $j\le n$,
\[
 y_j<z_{n,j}(u)<z_{n,j}(v)\le z_{n,j}(x^mu)<y_{j+1}.
\]
This proves \eqref{eq:mixed-gap}. For $j<n$, ordinary interlacing also gives $y_{j+1}<z_{n,j+1}(u)$, yielding \eqref{eq:same-gap}. Taking $j=n$ in the same-degree comparison above gives
$z_{n,n}(u)<z_{n,n}(v)$.
\end{proof}

\begin{theorem}[Simultaneous square--adjacent interlacing]\label{thm:triple}
On $\Dminus$ each of the ordered pairs $(H,W)$, $(W,V_1)$ and $(H,V_1)$ satisfies \eqref{eq:same-gap}--\eqref{eq:mixed-gap}. In particular,
\begin{align}
 z_{n,j}(H)&<z_{n,j}(W)<z_{n,j}(V_1)<z_{n,j+1}(H) &&(j<n),\label{eq:triple}\\
 z_{n+1,j}(H)&<z_{n,j}(H)<z_{n,j}(W)<z_{n,j}(V_1)
 <z_{n+1,j+1}(H) &&(j\le n).\label{eq:triple-mixed}
\end{align}
The terminal same-degree chain is $z_{n,n}(H)<z_{n,n}(W)<z_{n,n}(V_1)$. The pair $(W,V_1)$, and also $(W,V_2)$, satisfies the two strict interlacing assertions on the full domain $\DI$, where $H$ need not exist.
\end{theorem}
\begin{proof}
The required admissibility domains were established in Proposition~\ref{prop:domains}. For the single-step pairs, the ratios are
\[
 \frac{W(x)}{H(x)}=r_\nu(x),\qquad \frac{V_1(x)}{W(x)}=r_\nu(x),\qquad
 \frac{V_2(x)}{W(x)}=\frac{x}{r_\nu(x)}=r_{-\nu-1}(x).
\]
By Lemma~\ref{lem:ratios}, $r_\lambda$ strictly
increases and $r_\lambda(x)/x$ strictly decreases for
every real $\lambda$. Thus the pairs $(H,W)$,
$(W,V_1)$ and $(W,V_2)$ satisfy the hypotheses of
Lemma~\ref{lem:christoffel} with $m=1$ on their
respective admissibility domains. In particular,
both comparisons with base weight $W$ hold
throughout $\DI$.
For the pair $(H,V_1)$, we have $V_1(x)/H(x)=r_\nu^2(x)$ and
\[
 \frac{V_1(x)}{x^2H(x)}=\left(\frac{r_\nu(x)}{x}\right)^2.
\]
The first ratio strictly increases and the second strictly decreases. Lemma~\ref{lem:christoffel} therefore applies with $m=2$ and we obtain $z_{n,j}(H)<z_{n,j}(V_1)<z_{n,j+1}(H)$, $j<n$ and $z_{n+1,j}(H)<z_{n,j}(V_1)<z_{n+1,j+1}(H)$. We have already established $z_{n,j}(H)<z_{n,j}(W)<z_{n,j}(V_1)$ for all $j\le n$. The direct comparison supplies the strict upper endpoints $z_{n,j+1}(H)$ for $j<n$ and $z_{n+1,j+1}(H)$ for $j\le n$. Together with ordinary interlacing $z_{n+1,j}(H)<z_{n,j}(H)$, this yields \eqref{eq:triple} and \eqref{eq:triple-mixed}, including the terminal same-degree chain.
\end{proof}

Since $r_\nu(x) r_{-\nu-1}(x)=x$, the ratio $V_1(x)/(xH(x))=V_1(x)/V_2(x)$ is
\[
 \frac{V_1(x)}{V_2(x)}=\frac{r_\nu^2(x)}{x}=\left(\frac{r_\nu(x)}{\sqrt x}\right)^2.
\]
By the refined comparison in Lemma~\ref{lem:ratios}, this ratio decreases strictly for $d>0$, increases strictly for $d<0$, and equals $1$ at $d=0$. Thus, the corresponding zeros of $V_1$ lie left of those of $V_2$ for $d>0$, right for $d<0$, and coincide for $d=0$, throughout $\DI$. On $\Dminus$, for $d>0$ we have $ z_{n,j}(H)<z_{n,j}(V_1)<z_{n,j}(xH),$
whereas for $d<0$ we have $ z_{n,j}(H)<z_{n,j}(xH)<z_{n,j}(V_1).$ If we want to establish the full interlacing $z_{n,j}(H)<z_{n,j}(V_1)<z_{n,j+1}(H)$, $j<n$ for the case $d>0$. The ordinary Christoffel modification is sufficient since \(xH\) is the ordinary Christoffel modification of \(H\) and we have $z_{n,j}(H)<z_{n,j}(xH)<z_{n,j+1}(H)$, $j<n$. Combining these inequalities immediately gives the desired interlacing. In the case $d<0$, the ordering is reversed: $z_{n,j}(xH)<z_{n,j}(V_1)$. Using the same argument, we can not conclude $z_{n,j}(V_1)<z_{n,j+1}(H)$. This is why we need to introduce the double-Christoffel modification \(x^2H\). It follows that
$z_{n,j}(H)<z_{n,j}(V_1)
<z_{n,j}(x^2H)<z_{n,j+1}(H)$. Therefore, the double-Christoffel argument establishes the required interlacing regardless of the sign of \(d\).
This explains the use of Lemma~\ref{lem:christoffel}
with $m=2$. Under parameter reflection, $W$ remains invariant
while $V_1$ and $V_2$ are exchanged. The weight
$H$ is transformed into $V_1/x$, whose admissibility
domain is stated after \eqref{eq:canonical}.

\subsection{Parameter sensitivity}
Write $\xi_{n,j}=\xi_{n,j}(\alpha,\nu)=z_{n,j}(W)$, and interpret partial derivatives with the other parameter of the indicated coordinate system held fixed.
\begin{theorem}[Canonical zero sensitivity]\label{thm:sensitivity}
Throughout $\DI$, the moments, monic coefficients, norms and ordered zeros are real-analytic in $(\alpha,\nu)$ and in $(b,d)$, and locally real-analytic in $(b,\eta)$ including at $\eta=0$. For $n\ge1$, $1\le j\le n$,
\begin{equation*}
 \partial_\alpha\xi_{n,j}>0,\qquad \partial_\nu\xi_{n,j}>0,\qquad
 \partial_b\xi_{n,j}>0,\qquad \partial_\eta\xi_{n,j}<0.
\end{equation*}
The last derivative at zero is the physical right derivative and the derivative of the analytic extension. In particular, at fixed $b$, each zero strictly decreases with $\delta=|d|$, with $\partial_\delta\xi<0$ for $\delta>0$, and
\begin{equation}\label{eq:curvature}
 \partial_d\xi(b,0)=0,\qquad \partial_d^2\xi(b,0)=2\partial_\eta\xi(b,0)<0.
\end{equation}
\end{theorem}
\begin{proof}
\emph{Analyticity and differentiation of moments.}
The gamma arguments in \eqref{eq:moments} are positive on $\DI$. Hence, the moments are real-analytic in $(\alpha,\nu)$ there. The positive Hankel determinants and the moment system \eqref{eq:hankel-system} express each monic coefficient as a quotient of real-analytic functions with a nonvanishing denominator. The norm formula in \eqref{eq:recurrence} gives the same conclusion for the norms. Since every zero is simple, the implicit function theorem gives locally real-analytic zero branches, which agree with the ordered zeros. For related discussions concerning parameter
differentiation under integral representations involving
modified Bessel functions, see \cite{Cohl2011}. The linear transformation to $(b,d)$ preserves analyticity, and reflection $W(b,-d;x)=W(b,d;x)$ makes all these quantities (moments, monic coefficients, norms and ordered zeros) even in $d$. In particular, at $(b_0,0)$, their convergent local power series contain only terms of the form $(b-b_0)^j d^{2k}$. Replacing $d^{2k}$ by $\eta^k$ gives convergent power series in $(b-b_0,\eta)$. This proves local real-analytic dependence on \(\eta\), including at \(\eta=0\).

For the derivatives of the defining integrals, insert the two positive Macdonald integrals. The moment integrand becomes
\[
 x^{k+\alpha}t^{\nu-1}s^\nu e^{-t-s-x/t-x/s},\qquad x,t,s>0.
\]
Differentiation of order $i$ in $\alpha$ and $j$ in $\nu$ multiplies this integrand by $(\log x)^i(\log(ts))^j$. At an admissible point, choose a compact rectangle and a slightly larger rectangle still contained in the open domain $\DI$. For each finite derivative order and sufficiently small $\varepsilon>0$, we have
\[
 |\log x|^i|\log(ts)|^j
 \le C e^{\varepsilon(|\log x|+|\log(ts)|)}.
\]
The exponential on the right is bounded by $(x^\varepsilon+x^{-\varepsilon})((ts)^\varepsilon+(ts)^{-\varepsilon})$. Thus, uniformly on the smaller rectangle, the differentiated integrand is bounded by a constant times the sum of the four moment integrands at the corners of the larger rectangle. Their integrals are finite by \eqref{eq:moments}. This proves dominated differentiation of every finite order and, by linearity, the corresponding assertion for polynomial integrals with locally bounded parameter-dependent coefficients (and their derivatives when the coefficients are differentiated). Linear coordinate changes give the same justification in $(b,d)$.

At $d=0$, the weight is even in $d$, so Taylor's formula with integral remainder gives, for $d\ne0$ near zero,
\[
 \frac{W(b,d;x)-W(b,0;x)}{d^2}
 =\int_0^1(1-v)\partial_d^2W(b,vd;x)\,dv,
\]
where $W(b,d;x)$ denotes the same weight in the coordinates of \eqref{eq:canonical}. Consequently, $\partial_\eta W|_{\eta=0}=\tfrac12\partial_d^2 W|_{d=0}$, with the derivative in $\eta$ taken from the right. The uniform bounds above justify this differentiation in polynomial integrals as well.

\emph{Sensitivity in $\alpha,\nu,b$.}
For a differentiable parameter $\tau$, formula \eqref{eq:zero-variation} is now applicable with the score $S(x)=\partial_\tau\log W(x)$. At fixed $\nu$, the only $\alpha$-dependent factor in $W$ is $x^\alpha$; at fixed $d$, the only $b$-dependent factor in \eqref{eq:canonical} is $x^{b-1/2}$. Thus, both the $\alpha$ and the $b$ score are $\log x$, strictly increasing on $(0,\infty)$. In particular, for a zero $\xi$, substitution of $L(x)=Q_n(x)/(x-\xi)$ into \eqref{eq:zero-variation} gives
\begin{equation*}
 \partial_\alpha\xi=\frac{\displaystyle\int_0^\infty
 \frac{Q_n^2(x)}{x-\xi}\log(x/\xi)W(x)\,dx}{\displaystyle\int_0^\infty
 (Q_n(x)/(x-\xi))^2W(x)\,dx}>0.
\end{equation*}
The quotient is interpreted by cancellation at the zero; absolute integrability follows from the derivative bounds just proved. The analogous calculation proves $\partial_b\xi>0$.

For fixed $\alpha$, the admissible order interval is connected: it is $\nu>\max(-\alpha-1,-(\alpha+2)/2)$ when $\alpha>-1$. Differentiating the Macdonald integral with respect to its order and applying \eqref{eq:def expectation} and \eqref{eq:derivative of expentation} to the probability $p_{\lambda,x}(t)$ in Lemma~\ref{lem:ratios}, we obtain
\[
 \partial_\lambda\log\rho_\lambda(x)=\mathbb E[\log T],\qquad
 \partial_x\partial_\lambda\log\rho_\lambda(x)=-\Cov(\log T,T^{-1})>0.
\]
The last inequality follows from the opposite strict monotonicity of $\log T$ and $T^{-1}$. The $\nu$ score of $W$ is the sum of these two order scores, evaluated at $\lambda=\nu$ and $\lambda=\nu+1$, i.e., $S_\nu(x)=\partial_\nu\log\rho_\nu(x)+\partial_\nu\log\rho_{\nu+1}(x)$.
Therefore, it strictly increases with $x$, and \eqref{eq:zero-variation} proves $\partial_\nu\xi>0$.

\emph{Sensitivity in squared asymmetry.}
Yang and Zheng \cite[Theorem 2.6(i)]{YangZheng2017} prove strict concavity in the order of $K_a'(z)/K_a(z)$. Their Theorem 2.9 also directly gives the decreasing ratio of the two products at $0\le\delta_1<\delta_2$: in its notation take $u=1/2+\delta_1$, $v=1/2-\delta_2$ and $a=\delta_2-\delta_1$, and use evenness of $K$ in its order. Their Remark 2.10 treats the corresponding order derivatives, including the second derivative of $\log K_a(z)$ with respect to order. We provide a direct covariance proof to establish a pointwise strict mixed derivative of the $\eta$ score, with domination at $\eta=0$, and to transfer it to the scalar zeros and their fixed-point curvature. Put $z=2\sqrt x$ and use the Bessel-product formula \cite[Eq.~10.32.17]{DLMF}
\begin{equation}\label{eq:Kproduct}
 G_d(z)=K_{d-1/2}(z)K_{d+1/2}(z)
 =2\int_0^\infty K_1(2z\cosh t)\cosh(2dt)\,dt.
\end{equation}

For $\eta\ge0$, normalize the integrand in \eqref{eq:Kproduct} to the probability density
\[
\frac{q_{\eta,z}(t)}{G_{\sqrt\eta}(z)}= \frac{2K_1(2z\cosh t)\cosh(2\sqrt\eta\,t)}{G_{\sqrt\eta}(z)},\qquad t>0.
\]
Differentiating $\log\cosh(2\sqrt\eta\,t)$ with respect to $\eta$, and using its Taylor expansion at $\eta=0$, gives
\[
 A_\eta(t)=\begin{cases}t\tanh(2\sqrt\eta\,t)/\sqrt\eta,&\eta>0,\\2t^2,&\eta=0.\end{cases}
\]
Both factors $t$ and $\tanh(2\sqrt\eta\,t)$ are positive and strictly increasing for $t>0$ when $\eta>0$, and the limiting function $2t^2$ is also strictly increasing. The inequality $\tanh y\le y$ for $y\ge0$ gives $0\le A_\eta(t)\le2t^2$. Note that $\partial_\eta \log(q_{\eta,z}(t))=A_\eta(t)$ which implies $\partial_\eta q_{\eta,z}(t)=A_\eta(t)q_{\eta,z}(t)$. Differentiation in the product integral \eqref{eq:Kproduct} now yields
\[
\partial_\eta G_{\sqrt{\eta}}(z)
=\int_0^\infty \partial_\eta q_{\eta,z}(t)\,dt=
\int_0^\infty
A_\eta(t)q_{\eta,z}(t)\,dt
\]
dividing by $G_{\sqrt\eta}(z)$, we get $\mathbb E[A_\eta(T)]= \partial_\eta\log G_{\sqrt{\eta}}(z)$
with the right derivative at zero and $T$ distributed according to the displayed probability density. The logarithmic derivative of the kernel $q_{\eta,z}(t)$ with respect to $z$ is
\[
\partial_z \log q_{\eta,z}(t)= 2\cosh t\,\frac{K_1'(2z\cosh t)}{K_1(2z\cosh t)}
 =\frac{L(2z\cosh t)}{z},\qquad L(y)=y\frac{K_1'(y)}{K_1(y)}.
\]
The Bessel derivative identity gives $L(y)=-1-yK_0(y)/K_1(y)$. By the hyperbolic-cosine comparison in Lemma~\ref{lem:ratios}, $K_1(y)/K_0(y)$ strictly decreases, so $K_0(y)/K_1(y)$ strictly increases. Since this ratio is positive, $yK_0(y)/K_1(y)$ strictly increases and $L$ strictly decreases. For fixed $z>0$, $t\mapsto2z\cosh t$
is strictly increasing for \(t>0\). Hence, the kernel score $L(2z\cosh t)/z$ strictly decreases for $t>0$. Note that $\partial_z q_{\eta,z}(t)=\frac{L(2z\cosh t)}{z} q_{\eta,z}(t)$. Differentiation of the normalized expectation, using that $A_\eta$ does not depend on $z$, gives
\begin{align*}
& \partial_z\partial_\eta\log G_{\sqrt\eta}(z)
 =\frac{
\displaystyle\int_0^\infty
A_\eta(t)\partial_zq_{\eta,z}(t)\,dt
}{
G_{\sqrt{\eta}}(z)
}-
\frac{
\displaystyle\int_0^\infty
A_\eta(t)q_{\eta,z}(t)\,dt
}{
G_{\sqrt{\eta}}(z)^2
}
\partial_zG_{\sqrt{\eta}}(z)=\\
 &\mathbb E\left[A_\eta(T)\frac{L(2z\cosh T)}{z}\right]-\mathbb E[A_\eta(T)]\,\mathbb E\left[\frac{L(2z\cosh T)}{z}\right]
 ={}\Cov\left(A_\eta(T),\frac{L(2z\cosh T)}{z}\right)<0.
\end{align*}
Strictness follows from the \eqref{eq:independent-copy identity} because the probability density is positive and the two functions have opposite strict monotonicity.
The preceding covariance calculation involves differentiating an improper integral with respect to both \(z\) and \(\eta\).
For the differentiations on compact positive $z$ intervals and bounded orders, insert the integral representation of $K_1$ in \eqref{eq:Kproduct}. Derivatives of the unnormalized integrand in $z$ introduce powers of $\cosh t\cosh s$, while the order factors are bounded by exponentials in $t$. The first $\eta$ derivative introduces the factor $A_\eta(t)$, bounded by $2t^2$ uniformly down to zero. The resulting integrands are bounded by products of polynomial and hyperbolic factors and $e^{-2z_0\cosh t\cosh s}$, for some fixed $z_0>0$. These bounds are integrable: for $t,s\ge0$, $2\cosh t\cosh s\ge\cosh t+\cosh s$, so the exponential dominates the factors in both variables. The same bounds justify the mixed derivative at $\eta=0$ by continuity from the right (or by differentiation of the even Taylor expansion). In particular, the normalized expectations and the displayed covariance are finite.

At fixed $b$, the factor $4x^{b-1/2}$ in \eqref{eq:canonical} is independent of $\eta$. Its $\eta$ score is therefore $\partial_\eta\log G_{\sqrt\eta}(2\sqrt x)$, which strictly decreases in $x$ since $z=2\sqrt x$ strictly increases. Formula \eqref{eq:zero-variation} gives $\partial_\eta\xi<0$, including the right derivative at zero; by analyticity this equals the derivative of the extension. Finally, at $\delta>0$, $\partial_\delta\xi=2\delta\partial_\eta\xi<0$. For the signed coordinate $d$, differentiation of the analytic dependence on $d^2$ gives $\partial_d\xi=2d\partial_\eta\xi$ and $\partial_d^2\xi=2\partial_\eta\xi
+2d\partial_d(\partial_\eta\xi)=2\partial_\eta\xi
+4d^2\partial_\eta^2\xi$.
Hence, $\partial_d\xi(b,0)=0$ and $\partial_d^2\xi(b,0)=2\partial_\eta\xi(b,0)<0$, as in \eqref{eq:curvature}.
\end{proof}
The strict signs in $(\alpha,\nu)$ do not contradict reflection, which changes both parameters. In fact, $b=\alpha+\nu+1$ and $\eta=(\nu+1/2)^2$ give, by the chain rule,
\[
 \partial_\alpha\xi=\partial_b\xi,\qquad
 \partial_\nu\xi=\partial_b\xi+2d\partial_\eta\xi.
\]
Thus $\partial_\nu\xi-\partial_\alpha\xi=2d\partial_\eta\xi$.
Since $\partial_\eta\xi<0$, we obtain
\[
 \partial_\nu\xi>\partial_\alpha\xi,
      ~d<0,\qquad \partial_\nu\xi=\partial_\alpha\xi,
      ~d=0, \qquad \partial_\nu\xi<\partial_\alpha\xi,
      ~d>0.
\]
Furthermore, at fixed $b$, $ \partial_d\xi=2d\partial_\eta\xi,$
so each ordered zero is strictly increasing for
$d<0$ and strictly decreasing for $d>0$.
Hence it attains its unique maximum at $d=0$.
Its analyticity at this point follows from its
even analytic dependence on $d$.

Interlacing properties under continuous and integer
parameter shifts have been investigated extensively
for classical orthogonal polynomials; see
\cite{DriverJordaan2007,DriverMuldoon2019}.
We now establish sufficient parameter-shift conditions
for the adjacent Macdonald-product weights.

\subsection{Finite shifts}
\begin{theorem}[Finite-shift interlacing]\label{thm:shifts}
Let $u=W_{\alpha,\nu}$ with $(\alpha,\nu)\in\DI$, and $v=W_{\alpha+a,\nu+h}$ with $a,h\ge0$, not both zero. If $a+2h\le2$, then \eqref{eq:same-gap}--\eqref{eq:mixed-gap} hold. In particular, they hold for pure $\alpha$ shifts of size at most $2$ and pure $\nu$ shifts of size at most $1$. If $a+2h\le1$, the additional bound is
\[
 z_{n,j}(u)<z_{n,j}(v)\le z_{n,j}(xu)\qquad(j\le n),
\]
where the upper equality holds only for $a=1,h=0$. The analogous upper comparison with $x^2u$ at $a+2h\le2$ is strict except for $a=2,h=0$.

At fixed $b>0$, let $0\le\delta_1<\delta_2<b+1/2$, and set $u=\mathcal W_{b,\delta_2}$, $v=\mathcal W_{b,\delta_1}$. If $\delta_2-\delta_1\le2$, then the same strict gap inequalities hold. If $\delta_2-\delta_1\le1$, there is the stronger strict upper comparison $z_{n,j}(v)<z_{n,j}(xu)$.
\end{theorem}
\begin{proof}
All target weights in the original coordinates are admissible: the inequalities $\alpha>-1$, $\alpha+\nu+1>0$ and $\alpha+2\nu+2>0$ defining $\DI$ are preserved by nonnegative shifts. For $h>0$, we have
\[\begin{aligned}
 \frac{v(x)}{u(x)}&=x^aR_{\nu,h}(x)R_{\nu+1,h}(x),\\
 x\partial_x\log(v(x)/u(x))&=a+x\partial_x\log R_{\nu,h}(x)
                          +x\partial_x\log R_{\nu+1,h}(x).
\end{aligned}\]
The strict slope bounds \eqref{eq:ratio-slopes} therefore give
\[
 a<x\partial_x\log(v(x)/u(x))<a+2h.
\]
For $h=0$, the logarithmic slope equals $a>0$. Thus $v(x)/u(x)$ strictly increases in either case. If $a+2h\le m$, where $m=1$ or $2$, the logarithmic slope of the scaled ratio satisfies
\[
 x\partial_x\log\frac{v(x)}{x^mu(x)}=x\partial_x\log(v(x)/u(x))-m\le0.
\]
It is strictly negative if $h>0$ or if $h=0$ and $a<m$. The only constant scaled ratio occurs at $h=0$, $a=m$, when $v(x)=x^mu(x)$. Lemma~\ref{lem:christoffel} with the indicated $m$ gives the asserted gap inequalities and upper comparisons, with the stated equality cases ($a=1$, $m=1$ case).

For the fixed-$b$ asymmetry shift, let $h=\delta_2-\delta_1>0$ and $\lambda=\delta_1-1/2$. In the canonical coordinates, the lower Macdonald order changes from $\lambda$ to $\lambda+h$, whereas the exponent $\alpha$ changes by $-h$, i.e., we have $v(x)=x^\alpha
\rho_\lambda(x)\rho_{\lambda+1}(x)$ and $u(x)=x^{\alpha-h}\rho_{\lambda+h}(x)\rho_{\lambda+h+1}(x)$. Therefore
\[
 \frac{u(x)}{v(x)}=x^{-h}R_{\lambda,h}(x)R_{\lambda+1,h}(x),\qquad
 -h<x\partial_x\log(u(x)/v(x))<h.
\]
Unlike the first part of the proof, the lower bound is negative and the upper bound is positive. Therefore, the inequality alone does not determine whether \(u(x)/v(x)\) increases or decreases.
The score calculation in Theorem~\ref{thm:sensitivity} determines the sign within this interval. In fact, in the notations of \eqref{eq:Kproduct}, $u(x)/v(x)=G_{\delta_2}(z)/G_{\delta_1}(z)$, where $z=2\sqrt x$, and by the fundamental theorem of calculus, we obtain
\[
 \partial_z\log\frac{G_{\delta_2}(z)}{G_{\delta_1}(z)}
 =\int_{\delta_1^2}^{\delta_2^2}
    \partial_z\partial_\eta\log G_{\sqrt\eta}(z)\,d\eta<0.
\]
Since $\delta_2^2 > \delta_1^2$ and the integrand is strictly negative throughout the interval, its integral is strictly negative. Since $dz/dx>0$, this makes the logarithmic slope of $u(x)/v(x)$ strictly negative. In particular, since $\sqrt{x}>0$
\[
\begin{aligned}
x\partial_x\log\frac{u(x)}{v(x)}
&=
x\frac{dz}{dx}
\partial_z\log
\frac{G_{\delta_2}(z)}{G_{\delta_1}(z)}=
\sqrt x\,
\partial_z\log
\frac{G_{\delta_2}(z)}{G_{\delta_1}(z)}<0.
\end{aligned}
\]
Combining the two estimates gives
\[
 0<x\partial_x\log(v(x)/u(x))<h.
\]
Hence, $v(x)/u(x)$ increases strictly, and $v(x)/(x^mu(x))$ decreases strictly whenever $h\le m$, including at $h=m$. Lemma~\ref{lem:christoffel} gives the gap inequalities for $m=2$ and the stronger upper comparison with $xu$ for $m=1$, with strictness in both cases.
\end{proof}

The interlacing assertions for pure $\alpha$ shifts
are also instances of the power-modification
results of \cite{DimitrovIsmailRafaeli2013}.
The present extension concerns the non-polynomial
Macdonald-ratio modifications arising from order
shifts and fixed-$b$ asymmetry shifts.

\begin{remark}[Reflection-sensitive refinement]\label{rem:shift-refine}
Let $\delta_1=|\nu+1/2|$, $\delta_2=|\nu+h+1/2|$ in the original-coordinate shift. The sufficient condition for comparison with $x^m u$ ($m=1,2$) can be enlarged to
\[
 a+h+\max(\delta_1-\delta_2,0)\le m.
\]
Indeed, the original-coordinate shift changes $b$ by $a+h$. Formula \eqref{eq:canonical} therefore expresses $v(x)/u(x)=x^{a+h}G_{\delta_2}(z)/G_{\delta_1}(z)$, the Bessel products being evaluated at $z=2\sqrt x$. The logarithmic slope of the last factor is strictly negative if $\delta_2>\delta_1$, zero if equal, and strictly between $0$ and $\delta_1-\delta_2$ otherwise by the fixed-$b$ ratio estimate (which is independent of $b$). It follows that
\[
 x\partial_x\log(v(x)/u(x))\le a+h+\max(\delta_1-\delta_2,0),
\]
with strict inequality when $\delta_1\ne\delta_2$. The original-coordinate slope remains positive. Under the displayed sufficient condition, the scaled ratio $v(x)/(x^mu(x))$ thus decreases strictly unless $\delta_1=\delta_2$ and $a+h=m$, in which case $v(x)=x^mu(x)$. Lemma~\ref{lem:christoffel} gives the refined comparison with exactly this equality case for the upper comparison with $x^mu$. In particular, for pure order shifts ($a=0$)
on the canonical half-plane $\nu\ge-1/2$,
the sufficient condition reduces to $h\le m$.
Thus, shifts of size $0<h\le1$ admit the upper
comparison with $xu$, whereas shifts of size
$0<h\le2$ admit the upper comparison with
$x^2u$. These ranges are sufficient and are
not asserted to be optimal.
\end{remark}

\section{Strict connections and Euler structure}\label{sec:connections}
\subsection{Differential-functional identities}
We denote the functionals of $H,W,V_1,V_2$ by $\mathcal H,\mathcal U,\mathcal V_1,\mathcal V_2$, respectively, and use $E=xD_x$. The square identity below is obtained from Yakubovich's Eq.~(3.17); the adjacent identity likewise has its unweighted antecedent in the proof of his Proposition~4 \cite{Yakubovich2021Composition}.
\begin{proposition}\label{prop:functionals}
On $\Dminus$, let $c=\nu+(\alpha+1)/2>0$. For every polynomial $f$,
\begin{equation}\label{eq:square-functional}
 \mathcal U[f]=c\mathcal H[f]+\tfrac12\mathcal H[Ef].
\end{equation}
On $\DI$, for every polynomial $f$,
\begin{equation}\label{eq:adj-functional}
 \mathcal V_1[f]+\mathcal V_2[f]=b\mathcal U[f]+\mathcal U[Ef].
\end{equation}
The latter identity is reflection invariant. In the distributional convention $(D\mathcal L)[f]=-\mathcal L[f']$, these identities read
\[
 \mathcal U=c\mathcal H-\tfrac12D(x\mathcal H),\qquad
 D(x\mathcal U)=b\mathcal U-\mathcal V_1-\mathcal V_2.
\]
\end{proposition}
\begin{proof}
The identities \eqref{eq:rho-shift} give $(E\rho_\lambda)(x)=\lambda \rho_\lambda(x)-\rho_{\lambda+1}(x)$. Replacing \(\nu\) by \(\nu+1\) and using the recurrence in \eqref{eq:rho-shift} again, we get $(E\rho_{\nu+1})(x)=-x\rho_\nu(x)$. The product rule, in view of these relations, gives
\[
 (EH)(x)=(\alpha+2\nu)H(x)-2W(x),\qquad (EW)(x)=(b-1)W(x)-V_1(x)-V_2(x).
\]
where in the later relation, one must use \(b=\alpha+\nu+1\). For every polynomial $f$, the boundary terms $xf(x)H(x)$ on $\Dminus$ and $xf(x)W(x)$ on $\DI$ vanish. Indeed, at zero, an admissible product weight has the form described in Proposition~\ref{prop:domains}, with power strictly greater than $-1$; multiplication by $x$, then forces the limit to be zero even in the logarithmic cases. At infinity, the exponential factor dominates every polynomial power. Absolute convergence of the differentiated integrals follows from the pointwise identities above and finiteness of the moments of the related weights.

For either admissible base weight $u (=H~ or~ W)$, integration by parts consequently yields
\begin{align}\label{eq:integration by parts prop 5.1}
&\int_0^\infty f(x)(Eu)(x)\,dx=\int_0^\infty xf(x)u'(x)\,dx=\left[xf(x)u(x)\right]_0^\infty
-\int_0^\infty (xf(x))'u(x)\,dx.
\end{align}
Since $\lim_{x\to0^+}xf(x)u(x)=0=\lim_{x\to\infty}xf(x)u(x)$,
the above identity first with $EH$ and then with $EW$ gives
\begin{align*}
 &2\mathcal U[f]=(\alpha+2\nu+1)\mathcal H[f]+\mathcal H[Ef],\\
& \mathcal V_1[f]+\mathcal V_2[f]=b\mathcal U[f]+\mathcal U[Ef].
\end{align*}
The same integration-by-parts argument applies
to every test function $f\in C_c^\infty(\mathbb R)$
after extending the weights by zero to the
negative half-line.
These are \eqref{eq:square-functional} and \eqref{eq:adj-functional}. The constant $c$ is positive on $\Dminus$ since $\alpha+2\nu+1>0$ there. The weights \(H(x)\) and \(W(x)\) are originally defined on \((0,\infty)\).
To interpret them as distributions on the entire real line, we extend them by zero to the negative half-line. The same boundary behavior at $0$ eliminates the endpoint mass when differentiating the zero-extended densities $xH(x)$ and $xW(x)$. In particular, $D(x\mathcal H)[f]=-(x\mathcal H)[f']=-\mathcal H[xf']=-\mathcal H[Ef]$, and similarly for $\mathcal U$, giving the stated distributional identities. Under reflection $b,W$ are fixed and $V_1,V_2$ are exchanged, so the second identity is invariant.
\end{proof}

The moment ratio \eqref{eq:momentratio} also yields the polynomial-functional identity
\begin{equation*}
 \mathcal U[(E+\alpha+1)(E+b)(E+\alpha+2\nu+2)f]
 =4\mathcal U[x(E+b+1/2)f].
\end{equation*}

Indeed, since $Ex^k=kx^k$, the two sides evaluated at $f=x^k$ are respectively
\[
 (k+\alpha+1)(k+b)(k+\alpha+2\nu+2)\mu_k,
 \qquad 4(k+b+1/2)\mu_{k+1}.
\]
They coincide by \eqref{eq:momentratio}; linearity gives the identity for every polynomial on $\DI$.

On $\Dminus$, applying \eqref{eq:square-functional} to $x^k$ gives $\mu_k^W=(c+k/2)\mu_k^H$. For $0\le i,j<n$, the entry of the ordinary Hankel matrix $\mathbf H_n^W$ is thus $(c+(i+j)/2)(\mathbf H_n^H)_{ij}$. In matrix form, this reads
\[
 \mathbf H_n^W=c\mathbf H_n^H+\tfrac12(N\mathbf H_n^H+\mathbf H_n^HN),
 \qquad N=\diag(0,\ldots,n-1).
\]
Taking instead $f(x)=x^kQ_n(x)$, the product rule gives $(Ef)(x)=kx^kQ_n(x)+x^{k+1}Q_n'(x)$. Since $\mathcal U[x^kQ_n]=0$ for $k<n$, \eqref{eq:square-functional} yields
\[
 (c+k/2)\mathcal H[x^kQ_n]+\tfrac12\mathcal H[x^{k+1}Q_n']=0\quad(k<n).
\]
Independently, the gamma-product formula \eqref{eq:general-mellin} gives, on $\DI$,
\begin{equation}\label{eq:modified-moments}
 \frac{\mu_k^{V_1}}{\mu_k^W}=\frac{(k+b)(k+b+1/2+d)}{2k+2b+1},\qquad
 \frac{\mu_k^{V_2}}{\mu_k^W}=\frac{(k+b)(k+b+1/2-d)}{2k+2b+1}.
\end{equation}
For the first formula, put $s=k+\alpha+1$ in \eqref{eq:general-mellin}. Increasing the lower order from $\nu$ to $\nu+1$ and cancelling the common gamma factors gives
\[
 \frac{\mu_k^{V_1}}{\mu_k^W}
 =\frac{(s+\nu)(s+2\nu+1)}{2s+2\nu+1}.
\]
Here $s+\nu=k+b$ and $s+2\nu+1=k+b+1/2+d$. Reflection gives the second formula by replacing $d$ with $-d$. Their sum is $k+b$, in agreement with \eqref{eq:adj-functional} applied to $x^k$.

\subsection{Stieltjes representations and strict mixed Gram signs}
We first use the classical Bessel quotient formula
to establish a positive integral representation of
$r_\lambda$, which will subsequently be used to
derive the strict sign properties of the mixed
Gram matrix entries. By the definition of $\rho_\lambda$,
\[
 r_\lambda(x)=\sqrt x\frac{K_{\lambda+1}(2\sqrt x)}{K_\lambda(2\sqrt x)}.
\]
For $\lambda\ge0$, the recurrence $K_{\lambda+1}(z)=K_{\lambda-1}(z)+(2\lambda/z)K_\lambda(z)$ separates the constant $\lambda$ from this quotient. For $\lambda<0$, use $K_{-a}(z)=K_a(z)$ and $K_{1-a}(z)=K_{a-1}(z)$ with $a=-\lambda$. Thus, writing $a=|\lambda|$ in both cases, we obtain
\[
 r_\lambda(x)=\max(\lambda,0)+\sqrt x\frac{K_{a-1}(2\sqrt x)}{K_a(2\sqrt x)}.
\]
For $a>0$, set the numerator order to $a-1$ and the shift to one in Ismail's Stieltjes quotient formula \cite[Eq.~(2.1)]{Ismail1977Quotients}. The adjacent Bessel Wronskian is
\[
 J_a(y)Y_{a-1}(y)-J_{a-1}(y)Y_a(y)=\frac{2}{\pi y},
\]
which follows from $J_a(y)Y_a'(y)-J_a'(y)Y_a(y)=2/(\pi y)$ and the derivative identities for $J_a,Y_a$. The resulting Stieltjes formula is
\[
 \frac{K_{a-1}(\sqrt z)}{\sqrt z K_a(\sqrt z)}=
 \frac{2}{\pi^2}\int_0^\infty\frac{dt}{(z+t)t[J_a^2(\sqrt t)+Y_a^2(\sqrt t)]},\quad z>0.
\]
The same formula for $a=0$ is covered in his earlier Student $t$-distribution paper \cite{Ismail_1977} and includes denominator order zero. Setting $z=4x$ and multiplying by $2x$, we find
\[
 \sqrt x\frac{K_{a-1}(2\sqrt x)}{K_a(2\sqrt x)}
 =\frac{4x}{\pi^2}\int_0^\infty\frac{dt}{(4x+t)t[J_a^2(\sqrt t)+Y_a^2(\sqrt t)]}.
\]
Substitution of $t=4s$ now gives, for every real $\lambda$,
\begin{equation}\label{eq:CBF}
\begin{aligned}
 r_\lambda(x)&=\max(\lambda,0)+\int_0^\infty\frac{x}{x+s}\,d\sigma_\lambda(s),\quad
 d\sigma_\lambda(s)&=\frac{ds}{\pi^2s[J_{|\lambda|}^2(2\sqrt s)+Y_{|\lambda|}^2(2\sqrt s)]}.
\end{aligned}
\end{equation}
The Wronskian excludes simultaneous zeros of $J_a,Y_a$, so the density is strictly positive. To check its integrability, use the ordinary Bessel endpoint asymptotics \cite[Sections 10.7, 10.17]{DLMF}. At zero, for $a>0$,
\[
 J_a(2\sqrt s)\sim\frac{s^{a/2}}{\Gamma(a+1)},\qquad
 Y_a(2\sqrt s)\sim-\frac{\Gamma(a)}{\pi}s^{-a/2}.
\]
For $a=0$, $J_0(2\sqrt s)\sim1$ and $Y_0(2\sqrt s)\sim\pi^{-1}\log s$. At infinity, the leading sine and cosine terms give $J_a^2(2\sqrt s)+Y_a^2(2\sqrt s)\sim1/(\pi\sqrt s)$. Consequently, the density in \eqref{eq:CBF} is asymptotic to $s^{a-1}/\Gamma(a)^2$ at zero for $a>0$, to $1/[s(\log s)^2]$ at zero for $a=0$, and to $1/(\pi\sqrt s)$ at infinity. The first two asymptotic expressions are integrable near zero, and multiplication by $(1+s)^{-1}$ makes the tail integrable. Thus, $\int(1+s)^{-1}d\sigma_\lambda(s)<\infty$, and the integral component is nonzero for every real order.

In the terminology of \cite[Theorem 7.2, Remark 7.4]{SchillingSongVondracek2012}, $r_\lambda$ is a complete Bernstein function, whereas the shifted quotient
\[
 \frac{r_\lambda(x)-\max(\lambda,0)}{x}
 =\int_0^\infty\frac{d\sigma_\lambda(s)}{x+s}
\]
is a Stieltjes function; the multiplier itself is not the Stieltjes quotient. Strict positivity of the integral gives $r_\lambda(x)>\max(\lambda,0)$. For $0<x\le1$, the kernel $x/(x+s)$ is bounded by $(1+s)^{-1}$ and tends pointwise to zero as $x\to 0$. Dominated convergence therefore gives $r_\lambda(0+)=\max(\lambda,0)$. The large-argument asymptotics of $K$ give $r_\lambda(x)\sim\sqrt x$ as $x\to\infty$. Finally, $K_{-1/2}(z)=K_{1/2}(z)$ gives $r_{-1/2}(x)=\sqrt x$ and the recurrence gives $r_{1/2}(x)=1/2+\sqrt x$.

The general measure-modification factorization and the Bernstein-function mechanism for M-matrix (a positive-definite matrix whose off-diagonal entries are non-positive) connections are established in \cite[Lemma 2.16, Theorem 2.18 and Corollary 2.19]{GutlebOlverSlevinsky2025}. In particular, Lemma 2.16 concerns M-matrix triangular factors, Theorem 2.18 records a matrix-function sign principle, and Corollary 2.19 applies these to measure modifications. Instead of invoking the abstract matrix-function framework directly, the manuscript proves the required strict Gram signs using elementary orthogonality and the Cauchy kernel. The nonzero positive integral component forces strict signs in every off-diagonal Gram entry. Finite elimination then gives all-entry strictness in both connection directions. 

\begin{lemma}[Strict Cauchy and Gram signs]\label{lem:cbf-gram}
Let $u$ be positive on $(0,\infty)$ with all nonnegative moments finite, and let $p_n=p_n^u$. For $s>0$ and $i\ge j$,
\begin{equation}\label{eq:cauchy-sign}
 \int_0^\infty \frac{p_i(x)p_j(x)}{x+s}u(x)\,dx
 =\frac{p_j(-s)}{p_i(-s)}\int_0^\infty\frac{p_i(x)^2}{x+s}u(x)\,dx.
\end{equation}
This integral has strict sign $(-1)^{i+j}$. Suppose $v(x)=r(x)u(x)$ also has all moments finite and
\[
 r(x)=a_0+b_0x+\int_{(0,\infty)}\frac{x}{x+s}\,d\sigma(s),\qquad
 a_0,b_0\ge0,\quad \sigma\ge0,\ \sigma\ne0,\quad \int\frac{d\sigma(s)}{1+s}<\infty.
\]
Then its mixed Gram matrix $G_{ij}=\int p_i(x)p_j(x)v(x)$ satisfies
\begin{equation}\label{eq:gram-signs}
 (-1)^{i+j+1}G_{ij}>0\quad(i\ne j).
\end{equation}
\end{lemma}
\begin{proof}
Fix $s>0$ and $i\ge j$. The quotient $(p_j(x)-p_j(-s))/(x+s)$ is a polynomial of degree at most $j-1$ (zero if $j=0$). Thus orthogonality against $p_i$ gives
\[
 \int_0^\infty\frac{p_i(x)p_j(x)}{x+s}u(x)\,dx
 =p_j(-s)\int_0^\infty\frac{p_i(x)}{x+s}u(x)\,dx.
\]
Applying the same argument to the quotient formed with $p_i$ gives
\[
 \int_0^\infty\frac{p_i(x)^2}{x+s}u(x)\,dx
 =p_i(-s)\int_0^\infty\frac{p_i(x)}{x+s}u(x)\,dx.
\]
All the integrals exist because $x+s\ge s>0$ and the polynomial moments are finite. The zeros of $p_i$ are positive, and monicity gives $p_i(-s)=(-1)^i\prod_{k=1}^i(s+z_{i,k}(u))\ne0$. Eliminating the common integral proves \eqref{eq:cauchy-sign}. The beauty of this identity is that it converts an integral involving two different polynomials, whose product changes sign, into an integral involving the square of a single polynomial, whose sign is known. The integral of the square on its right-hand side is strictly positive, so the sign is $(-1)^{i+j}$.

For $i>j$, use $x/(x+s)=1-s/(x+s)$ and orthogonality to obtain
\[
 \int_0^\infty \frac{x}{x+s}p_i(x)p_j(x)u(x)\,dx
 =-s\frac{p_j(-s)}{p_i(-s)}\int_0^\infty\frac{p_i(x)^2}{x+s}u(x)\,dx.
\]
This pairing has strict sign $(-1)^{i+j+1}$; symmetry covers $i<j$. Tonelli for the absolute integrand gives
\begin{align*}
 &\int_0^\infty\int_0^\infty\frac{x}{x+s}|p_i(x)p_j(x)|u(x)\,dx\,d\sigma(s)\le\int_0^\infty |p_i(x)p_j(x)|v(x)\,dx<\infty.
\end{align*}
The final inequality follows from the finite moments of $v$. Now, Fubini's theorem permits the interchange of integrations and the integral component of $r$ may be inserted into the Gram entry $G_{ij}
=\int_0^\infty p_i(x)p_j(x)r(x)u(x)\,dx$.
The constant term $a_0$ contributes zero when $i\ne j$. For $i>j$, the three-term recurrence gives $\int xp_i(x)p_j(x) u(x)=h_i^u$ if $i=j+1$, and zero if $i>j+1$. Hence the linear term is either zero or has the required positive sign on the first subdiagonal. Combining these facts, we have for $i>j$
\begin{align*}
 (-1)^{i+j+1}G_{ij}={}&b_0h_i^u\delta_{i,j+1}+\int_{(0,\infty)}s\left|\frac{p_j(-s)}{p_i(-s)}\right|
 \left(\int_0^\infty\frac{p_i(x)^2}{x+s}u(x)\,dx\right)d\sigma(s)>0.
\end{align*}
Strictness follows because the integrand of the second term is positive for every $s>0$ and $\sigma\ne0$. This proves \eqref{eq:gram-signs}. An increasing multiplier alone need not give strictness, e.g., for $r(x)=x$, the integral component is absent (since $\sigma=0$) and the mixed Gram matrix becomes tridiagonal.
\end{proof}

Spectral transformations of orthogonality measures
provide an established framework for relating distinct
orthogonal polynomial sequences; see, for example,
\cite{Zhedanov1997}. In the present setting, the
modifications are generally non-rational and are
governed by quotients of Macdonald functions.

\subsection{Connection coefficients}
\begin{theorem}[Strict square--adjacent connections]\label{thm:connections}
For any of the ordered pairs $(u,v)=(H,W)$ on $\Dminus$, or $(W,V_1),(W,V_2)$ on $\DI$, let $p_n=p_n^u$, $q_n=p_n^v$. Their monic connection expansions satisfy
\begin{equation}\label{eq:connections}
 \begin{aligned}
 q_n(x)&=p_n(x)+\sum_{j<n}C_{nj}p_j(x),&(-1)^{n+j}C_{nj}&>0,\\
 p_n(x)&=q_n(x)+\sum_{j<n}B_{nj}q_j(x),&(-1)^{n+j+1}B_{nj}&>0
 \end{aligned}
\end{equation}
for every $n\ge1$, $0\le j<n$. In particular, every lower-degree connection coefficient is nonzero. The two full-domain connections are exchanged by reflection and coincide at $d=0$. Positive-leading orthonormal versions have the same strict signs.
\end{theorem}
\begin{proof}
For the three pairs, the ratios are $r_\nu,r_\nu,r_{-\nu-1}$, respectively, so Lemma~\ref{lem:cbf-gram} applies by \eqref{eq:CBF}. The following finite strictness proof works for any weight ratio
satisfying the hypotheses of Lemma~\ref{lem:cbf-gram} and uses the established triangular measure-modification mechanism \cite[Lemma 2.16 and Corollary 2.19]{GutlebOlverSlevinsky2025}.

Use polynomial columns $q=Cp$, $p=Bq$, so $C,B$ are inverse unit lower-triangular matrices by monicity and uniqueness of the expansions. Work on a leading section of size $N$, with indices $0,\ldots,N-1$. The relation $p=Bq$ and orthogonality of $q$ with respect to $v$ (i.e., $\int_0^\infty q_i(x)q_j(x)v(x)\,dx
=h_i^v\delta_{ij}$) give
\begin{align}\label{eq:G=BHB}
 G=\int_0^\infty p(x)p(x)^Tv(x)=B\left(\int_0^\infty q(x)q(x)^Tv(x)\right)B^T=B H_v B^T,
 \qquad H_v=\diag(h_i^v).
\end{align}
This matrix is positive definite, since its quadratic form is the squared norm of a nonzero polynomial in $v$. Set $D=\diag((-1)^j)$ on this section. Then $D^2=I$, and the diagonal matrix $H_v$ commutes with $D$. Hence
\[
 A:=DGD=(DBD)H_v(DBD)^T.
\]
By \eqref{eq:gram-signs}, $A$ is symmetric positive definite with strictly negative off-diagonal entries. The displayed factorization is its unique unit lower-triangular $LDL^T$ factorization.

Consider the first elimination step, writing $A$ in blocks as
\[
 A=\begin{pmatrix}a_{00}&a^T\\a&A_1\end{pmatrix},\qquad
 S=A_1-aa^T/a_{00}.
\]
The pivot $a_{00}$ is positive, and the vector $a$ has strictly negative entries. The Schur complement $S$ is positive definite, and for distinct remaining indices $i,j$ its entries satisfy
\[
 S_{ij}=a_{ij}-\frac{a_{i0}a_{0j}}{a_{00}}<0.
\]
Moreover, the first-column elimination multipliers $a_{i0}/a_{00}$ are strictly negative. The same argument applies to each successive Schur complement, proving by induction that all entries below the diagonal in the unit lower factor $DBD$ are strictly negative. Since $(DBD)_{ij}=(-1)^{i+j}B_{ij}$, the second sign convention in \eqref{eq:connections} follows.

We may therefore write $DBD=I-T$, where $T$ is strictly lower triangular with $T_{ij}>0$ for $i>j$. On the section of size $N$, $T^N=0$. Consequently,
\[
 DCD=(DBD)^{-1}=(I-T)^{-1}=I+T+\cdots+T^{N-1}.
\]
All terms on the right are entrywise nonnegative, and each entry below the diagonal is at least the corresponding strictly positive entry of $T$. So, $(DCD)_{ij}=(-1)^{i+j}C_{ij}$ proves the first sign convention of \eqref{eq:connections}. 

Each coefficient of degree $n$ is determined on any leading section with $N>n$, so the conclusion holds for all degrees without an infinite matrix inversion.

The same factorization also gives $A^{-1}=(DCD)^TH_v^{-1}(DCD)$. Each entry of this product is strictly positive: for indices $i,j$, the summand with row index $\max(i,j)$ is positive and all other summands are nonnegative.

For the orthonormal polynomial columns $\widehat p=H_u^{-1/2}p$ and $\widehat q=H_v^{-1/2}q$, the two connection matrices become $H_v^{-1/2}CH_u^{1/2}$ and $H_u^{-1/2}BH_v^{1/2}$. Both are obtained by positive diagonal scalings, preserving every sign. The exchange of $V_1,V_2$ under \eqref{eq:reflection}, with $W$ fixed, proves the reflection assertion by uniqueness of the monic polynomials and their expansions. At $d=0$, both ratios $V_1(x)/W(x),V_2(x)/W(x)$ are $r_{-1/2}(x)=\sqrt x$, so the two modifiers, and hence the two connections, coincide.
\end{proof}

The connection coefficients in \eqref{eq:connections} can actually be computed from the moments of the orthogonality measures. Indeed, each $G_{ij}$ is a finite linear combination of the moments of $v$, with coefficients determined by $p_i,p_j$. Let $G_n=(G_{ij})_{i,j<n}$ and $g_n=(G_{in})_{i<n}$. Writing $c_n=(C_{n0},\ldots,C_{n,n-1})^T$, orthogonality of $q_n$ against $p_i$ in $v$ gives
\begin{align*}
&\int_0^\infty
\left[p_n(x)+\sum_{j=0}^{n-1}C_{nj}p_j(x)\right]
p_i(x)v(x)\,dx=0.\\
\Longrightarrow~& G_{in}+\sum_{j<n}G_{ij}C_{nj}=0\quad(i<n)\quad
 \Longrightarrow~ \quad G_nc_n=-g_n.
\end{align*}
Thus, $c_n=-G_n^{-1}g_n$, with $G_n$ positive definite. Alternatively, the $LDL^T$ recursion computes $B$ and the norm diagonal directly from $G=BH_vB^T$.
Entrywise, the factorization gives $G_{ij}
=\sum_{k=0}^{\min(i,j)}
B_{ik}h_k^vB_{jk}.$
Since \(B_{jj}=1\), the diagonal entries satisfy $ h_j^v=G_{jj}-\sum_{k<j}B_{jk}^2h_k^v$.
For $i>j$, $G_{ij}
=B_{ij}h_j^v
+\sum_{k=0}^{j-1}B_{ik}B_{jk}h_k^v$. Solving for \(B_{ij}\) gives
\[
B_{ij}=\frac{G_{ij}-\sum_{k<j}B_{ik}B_{jk}h_k^v}{h_j^v}.
\]
One may also evaluate $B_{nj}=\int p_n(x)q_j(x)v(x)/h_j^v$ by projecting the inverse connection onto $q_j$. Similarly, the forward connection coefficients can be written as $C_{nj}
=
\frac{1}{h_j^u}
\int_0^\infty q_n(x)p_j(x)u(x)\,dx$. These are finite positive-Gram constructions.

For $H\to W$, comparison of the coefficients of $x^{n-1}$ in $Q_n(x)=P_n(x)+C_{n,n-1}P_{n-1}(x)+\cdots$ and using Vieta's formulas
\begin{align*}
&P_n(x)
=x^n-
\left(\sum_{j=1}^nz_{n,j}(H)\right)x^{n-1}
+\cdots, \quad Q_n(x)
=x^n-
\left(\sum_{j=1}^nz_{n,j}(W)\right)x^{n-1}
+\cdots
\end{align*}
gives
\[
 C_{n,n-1}=\sum_{j=1}^n z_{n,j}(H)-\sum_{j=1}^n z_{n,j}(W)<0.
\]
The inequality follows from Theorem~\ref{thm:triple}, independently of the Gram signs. The first subdiagonal thus also measures the negative of the total displacement of the zeros under this modification.

\subsection{Euler expansions}
Differential structure relations constitute an important
part of the theory of classical and semiclassical
orthogonal polynomials; see, for example,
\cite{MarcellanSfaxi2007}. Here we investigate the
structure induced by the Euler operator for
Macdonald-product weights.
\begin{theorem}[Strict Euler structure]\label{thm:euler}
For the adjacent OPS throughout $\DI$ and the square OPS on its maximal domain $\Dminus$,
\begin{align}
 (EQ_n)(x)&=nQ_n(x)+\sum_{j<n}a_{n,j}Q_j(x),&(-1)^{n+j+1}a_{n,j}&>0,\label{eq:adj-euler}\\
 (EP_n)(x)&=nP_n(x)+\sum_{j<n}e_{n,j}P_j(x),&(-1)^{n+j+1}e_{n,j}&>0.\label{eq:square-euler}
\end{align}
The coefficients $a_{n,n-1}$ and $e_{n,n-1}$ are respectively the sums of the zeros of $Q_n$ and $P_n$. The adjacent coefficients are invariant under reflection. Neither expansion can have a degree-independent finite lower band for the Euler operator $E$.
\end{theorem}
\begin{proof}
Let \(P_n\) and \(Q_n\) denote the monic orthogonal polynomials associated with \(H\) and \(W\), respectively. The operator $E$ preserves the spaces of polynomials of degree at most $n$. Thus, the expansions in \eqref{eq:adj-euler}--\eqref{eq:square-euler} exist with the indicated diagonal coefficients. It remains to determine the signs of the lower coefficients.

On $\Dminus$, put $G^H_{ij}=\mathcal U[P_iP_j]$. Applying \eqref{eq:square-functional} to $P_iP_j$ and using the product rule gives
\[
 G^H_{ij}=c\mathcal H[P_iP_j]
 +\tfrac12\mathcal H[(EP_i)P_j+P_i(EP_j)].
\]
For $i=j=n$, orthogonality gives $\mathcal H[P_n(EP_n)]=nh_n^H$, since $EP_n-nP_n$ has degree at most $n-1$. For $i=n>j$, the first term vanishes, as does $\mathcal H[P_n(EP_j)]$ because $EP_j$ has degree at most $j$. The remaining term is determined by the coefficient of $P_j$ in $EP_n$:
\[
 \mathcal H[(EP_n)P_j]=e_{n,j}h_j^H\qquad(n>j).
\]
Thus,
\begin{align}
 G^H_{nn}&=(c+n)h_n^H,& G^H_{nj}&=\tfrac12 e_{n,j}h_j^H &&(n>j).\label{eq:diag-H}
\end{align}
The square diagonal identity at $\alpha=0$ and $\nu>-1/2$ reduces after orthonormal normalization to Yakubovich's Proposition~6, Eq.~(4.5) in \cite{Yakubovich2021Composition}. The overlap uses the finite square measure in his Eq.~(4.1). In that normalization the identity is $\mathcal U[(P_n/\sqrt{h_n^H})^2]=\nu+n+1/2$.

On $\DI$, put $G^{(\ell)}_{ij}=\mathcal V_\ell[Q_iQ_j]$. The adjacent functional identity \eqref{eq:adj-functional} gives
\begin{align*}
 G^{(1)}_{ij}+G^{(2)}_{ij}
 &=b\mathcal U[Q_iQ_j]+\mathcal U[(EQ_i)Q_j+Q_i(EQ_j)].
\end{align*}
For $i=j=n$, each Euler pairing equals $nh_n$. For $i=n>j$, $\mathcal U[Q_nQ_j]=\mathcal U[Q_n(EQ_j)]=0$, while $\mathcal U[(EQ_n)Q_j]=a_{n,j}h_j$. Hence,
\begin{align}
 G^{(1)}_{nn}+G^{(2)}_{nn}&=(b+2n)h_n,&
 G^{(1)}_{nj}+G^{(2)}_{nj}&=a_{n,j}h_j &&(n>j).\label{eq:diag-W}
\end{align}
By \eqref{eq:CBF} and Lemma~\ref{lem:cbf-gram}, the three mixed Gram matrices have strict signs \eqref{eq:gram-signs}. In particular, the two adjacent summands cannot cancel. For $n>j$,
\begin{align*}
 (-1)^{n+j+1}e_{n,j}&=\frac{2(-1)^{n+j+1}G^H_{nj}}{h_j^H}>0,\quad
 (-1)^{n+j+1}a_{n,j}=\frac{(-1)^{n+j+1}(G^{(1)}_{nj}+G^{(2)}_{nj})}{h_j}>0.
\end{align*}
This proves \eqref{eq:adj-euler}--\eqref{eq:square-euler}.

For the first subdiagonal, write $S_n=\sum_{j=1}^n z_{n,j}(W)$. Monicity gives $Q_n(x)=x^n-S_nx^{n-1}+\cdots$, hence the coefficient of $x^{n-1}$ in $EQ_n$ is $-(n-1)S_n$. On the right of the Euler expansion, it is $-nS_n+a_{n,n-1}$. Equating the two gives $a_{n,n-1}=S_n$. The identical calculation for $P_n$ yields $e_{n,n-1}=\sum_{j=1}^n z_{n,j}(H)$.

Reflection fixes every $Q_n$ and hence also $EQ_n$. Uniqueness of the polynomial expansion proves invariance of every adjacent Euler coefficient. Finally, a uniform finite lower band of width $r$ would require the coefficient at $j=0$ to vanish whenever $n>r$. This contradicts the strict signs just proved. The theorem proves the absence of a finite lower-band representation for the specific operator $E$ only. It does not exclude the possibility of finite-band relations involving any other differential or semiclassical relations.
\end{proof}

To distinguish the differential operator $E=xD_x$ from its matrices, write $EP=\mathsf E P$ and $EQ=\mathsf A Q$ in the polynomial-column convention. Let $H_u$ denote the diagonal of monic norms. For example, the matrix of pairings $\mathcal H[(EP_i)P_j]$ is $\mathsf E H_H$, whereas $\mathcal H[P_i(EP_j)]$ gives $H_H\mathsf E^T$. The analogous identities hold for the adjacent family. Thus, the product-rule calculations in Theorem~\ref{thm:euler} can be written as
\begin{align}
 G^H&=c H_H+\tfrac12(\mathsf E H_H+H_H\mathsf E^T),\label{eq:GramH}\\
 G^{(1)}+G^{(2)}&=b H_W+\mathsf A H_W+H_W\mathsf A^T.\label{eq:GramW}
\end{align}
With $N=\diag(j)$ and $ \operatorname{sl}$ the strictly lower part, the terms $H_H\mathsf E^T$ and $H_W\mathsf A^T$ are upper triangular. Hence, $\operatorname{sl}(H_H\mathsf E^T)=0$ and $\operatorname{sl}(H_W\mathsf A^T)=0$. Applying \(\operatorname{sl}\) to both sides of \eqref{eq:GramH} gives
\[
2\operatorname{sl}(G^H)
={}2c\operatorname{sl}(H_H)
+\operatorname{sl}(\mathsf EH_H)
+\operatorname{sl}(H_H\mathsf E^T) \Longrightarrow 2\operatorname{sl}(G^H)=\operatorname{sl}(\mathsf EH_H)
\]
Since \(H_H\) is diagonal, extracting the strictly lower part commutes with multiplication by \(H_H\): $\operatorname{sl}(\mathsf EH_H)
=\operatorname{sl}(\mathsf E)H_H.$ Consequently, $\operatorname{sl}(\mathsf E)
=2\operatorname{sl}(G^H)H_H^{-1}$. As a result,
extracting the strictly lower parts of \eqref{eq:GramH} and \eqref{eq:GramW} yields
\[
 \mathsf E=N+\operatorname{sl}(\mathsf E)=N+2\operatorname{sl}(G^H)H_H^{-1},\quad
 \mathsf A=N+\operatorname{sl}(\mathsf A)=N+\operatorname{sl}(G^{(1)}+G^{(2)})H_W^{-1}.
\]
These formulas determine the Euler matrices from finite mixed Gram data. In the corresponding orthonormal basis, each Euler matrix is conjugated by $H_u^{-1/2}$ on the left and $H_u^{1/2}$ on the right, and each mixed Gram matrix by $H_u^{-1/2}$ on both sides. The norm diagonals in the Gram formulas are then replaced by $I$. All these identities hold entrywise or on finite leading sections.

\begin{theorem}[Euler structure for general two-order products]\label{thm:general-euler}
Let $w(x)=x^\alpha\rho_p(x)\rho_q(x)$ with real $\alpha,p,q$ satisfying \eqref{eq:product-domain}. Its monic OPS $p_n^w$ has, for $n\ge1$, the expansion
\[
 (E p_n^w)(x)=n p_n^w(x)+\sum_{j=0}^{n-1}e_{n,j}^w p_j^w(x),
 \qquad (-1)^{n+j+1}e_{n,j}^w>0\quad(0\le j<n).
\]
\end{theorem}
\begin{proof}
By Proposition~\ref{prop:domains}, all polynomial moments are finite on the stated domain. The modified weights are
\[
 r_p(x)w(x)=x^\alpha\rho_{p+1}(x)\rho_q(x),\qquad r_q(x)w(x)=x^\alpha\rho_p(x)\rho_{q+1}(x).
\]
Their admissibility follows from \eqref{eq:product-domain}, because increasing one order cannot decrease its contribution $\min(p,0)$ or $\min(q,0)$ to the origin power. By $(E\rho_\lambda)(x)=(\lambda-r_\lambda(x))\rho_\lambda(x)$ and the product rule,
\begin{equation}\label{eq:Ew}\begin{aligned}
(Ew)(x)&=E(x^\alpha)\rho_p(x)\rho_q(x)+x^\alpha(E\rho_p)(x)\rho_q(x)\\ &\quad+x^\alpha\rho_p(x)(E\rho_q)(x)\\ &=(\alpha+p+q)w(x)-(r_p(x)+r_q(x))w(x).
\end{aligned}\end{equation}
The endpoint estimates in Proposition~\ref{prop:domains} give $xf(x)w(x)\to0$ at both endpoints for every polynomial $f$, including when one or both orders are zero. The differential identity and finiteness of the moments of all three weights justify absolute integrability.
Multiplying \eqref{eq:Ew} by an arbitrary polynomial \(f\) and integrating by parts, as in \eqref{eq:integration by parts prop 5.1}, yields
\begin{align*}
&\int_0^\infty(r_p(x)+r_q(x))f(x)w(x)\,dx
=(\alpha+p+q)\int_0^\infty f(x)w(x)\,dx-\int_0^\infty f(x)(Ew)(x)\,dx\\
& \int_0^\infty (r_p(x)+r_q(x))f(x)w(x) \,dx=(\alpha+p+q+1)\int_0^\infty f(x)w(x) \,dx\\ &\quad+\int_0^\infty(Ef)(x)w(x) \,dx.
\end{align*}
Taking $f(x)=p_n^w(x) p_j^w(x)$ with $n>j$, the first term on the right vanishes by orthogonality. By the product rule the second term is the sum of the pairings of $Ep_n^w$ with $p_j^w$ and of $p_n^w$ with $Ep_j^w$. The latter pairing vanishes by orthogonality, while the former equals $e_{n,j}^wh_j^w$. Consequently,
\[
 e_{n,j}^wh_j^w=\int_0^\infty p_n^w(x)p_j^w(x)r_p(x)w(x)\,dx
 +\int_0^\infty p_n^w(x)p_j^w(x)r_q(x)w(x)\,dx.
\]
By Lemma~\ref{lem:cbf-gram}, each mixed Gram term on the right has the strict sign $(-1)^{n+j+1}$. Their sum cannot cancel, and division by $h_j^w>0$ proves the assertion. The square and adjacent cases are particular cases of this same strict structure, obtained from the established differential and complete Bernstein characterizations.
\end{proof}

\section{Norms, Hankel determinants and recurrence bounds}\label{sec:inequalities}
All norms and determinants in this section refer to the raw, unnormalized weights. Normalization by the total mass would change $h_n^u$ by a factor $1/\mu_0^u$ and $\Delta_n^u$ by $(\mu_0^u)^{-n}$; the cross-measure inequalities are not asserted for these separately normalized quantities.

\subsection{Strict norm and determinant comparisons}
\begin{theorem}[Norm bounds]\label{thm:norms}
On $\Dminus$,
\begin{align}
 h_n^W&<(c+n)h_n^H &&(n\ge1),\label{eq:norm-H}\\
 \frac{\Delta_n^W}{\Delta_n^H}&<(c)_n &&(n\ge2).\label{eq:det-H}
\end{align}
Equality in the corresponding weak bounds holds at $n=0$ for \eqref{eq:norm-H} and at $n=0,1$ for \eqref{eq:det-H}. For $\nu>0$, $h_n^W>\nu h_n^H$ for every $n\ge0$.
On $\DI$,
\begin{equation}\label{eq:norm-sum}
 h_n^{V_1}+h_n^{V_2}<(b+2n)h_n\qquad(n\ge1),
\end{equation}
with equality at $n=0$. Moreover, for every $n\ge0$,
\[
 h_n^{V_1}>\max(\nu,0)h_n,\qquad h_n^{V_2}>\max(-\nu-1,0)h_n.
\]
The signs of $h_n^{V_1}-h_n^{V_2}$ for $n\ge0$ and of $\Delta_n^{V_1}-\Delta_n^{V_2}$ for $n\ge1$ are both the sign of $d$, with equality exactly at $d=0$.
\end{theorem}
\begin{proof}
For any of the three pairs in Theorem~\ref{thm:connections}, write $p_n=p_n^u$ and $q_n=p_n^v$. Every monic polynomial $p_n$ of degree $n$ is of the form $q_n+R$ with $\deg R<n$, and orthogonality with respect to $v$ gives
\[
 \int(q_n(x)+R(x))^2v(x)=h_n^v+\int R^2(x)v(x).
\]
In particular, taking $R=p_n-q_n$ shows that
\[
 \int p_n^2(x)v(x)=h_n^v+\int(p_n(x)-q_n(x))^2v(x).
\]
For $n\ge1$, the strict connection coefficients imply $p_n\ne q_n$, so the last integral is positive and $h_n^v<
\int_0^\infty (p_n^u(x))^2v(x)\,dx,
~ n\geq1.$ 
For $n=0$, both polynomials are $1$ and equality holds.

Applying the minimum property to the pair $(u,v)=(H,W)$ on $\Dminus$, the diagonal identity \eqref{eq:diag-H} now yields
\[
 h_n^W<\int P_n^2(x)W(x)=G_{nn}=(c+n)h_n^H\qquad(n\ge1),
\]
with $h_0^W=ch_0^H$. Since $\Delta_n^u=\prod_{j=0}^{n-1}h_j^u$ by \eqref{eq:recurrence},
\[
 \frac{\Delta_n^W}{\Delta_n^H}
 =\prod_{j=0}^{n-1}\frac{h_j^W}{h_j^H}
 <\prod_{j=0}^{n-1}(c+j)=(c)_n\qquad(n\ge2).
\]
At $n=1$, the only factor is $c$, and at $n=0$ both products are empty. For the pairs $(W,V_1)$ and $(W,V_2)$ on $\DI$, apply the minimum property to $Q_n$ in each modified measure. Adding the two strict inequalities and using \eqref{eq:diag-W} gives 
\[
 h_n^{V_1}+h_n^{V_2}<\int_0^\infty Q_n^2(x)(V_1(x)+V_2(x))\,dx=G^{(1)}_{nn}+G^{(2)}_{nn}=(b+2n)h_n
 \qquad(n\ge1),
\]
with equality at $n=0$.
The minimum principle tells us that $h_n^v<G_{nn}$, $n \ge 1$.
The exact norm reduction is given by the following Schur complement. With $c_n=(C_{n0},\ldots,C_{n,n-1})^T$ as in Section~\ref{sec:connections}, the expansion of $q_n$ in the $p$ basis using the connection expansion $q_n(x)=p_n(x)+\sum_{j=0}^{n-1}C_{nj}p_j(x).$
gives
\[
 h_n^v=\int_0^\infty q_n^2(x)v(x)\,dx
=G_{nn}+2c_n^Tg_n+c_n^TG_nc_n.
\]
Substitution of $G_nc_n=-g_n$ yields the Schur complement of $G_n$ in the leading Gram matrix of size $n+1$:
\begin{equation}\label{eq:schur}
 h_n^v=G_{nn}-g_n^TG_n^{-1}g_n\qquad(n\ge1).
\end{equation}
Here, $G_n^{-1}$ is positive definite and $g_n\ne0$ by \eqref{eq:gram-signs}. Thus, the correction is strictly positive; in fact, it is $\int(p_n(x)-q_n(x))^2v(x)$. Applying \eqref{eq:schur} separately to the two pairs with base weight $W$ shows that 
\[
h_n^{V_1}+h_n^{V_2}
=(b+2n)h_n
-\mathcal C_n^{(1)}
-\mathcal C_n^{(2)}, \quad \mathcal C_n^{(\ell)}
=(g_n^{(\ell)})^T
(G_n^{(\ell)})^{-1}g_n^{(\ell)}>0, \quad n \ge 1.
\]
For the pair \((H,W)\),
\[
h_n^W=(c+n)h_n^H-\mathcal C_n^{H,W}, \quad \mathcal C_n^{H,W}
=(g_n^H)^T(G_n^H)^{-1}g_n^H>0, \quad n \ge 1.
\]

For the lower bounds, \eqref{eq:CBF} implies $r_\lambda(x)>\max(\lambda,0)$ for $x>0$. More generally, if $v(x)>a_0u(x)$ with $a_0\ge0$, the minimum property in the base weight yields
\[
 h_n^v=\int q_n^2(x)v(x)>a_0\int q_n^2(x)u(x)\ge a_0h_n^u.
\]
Apply this with the ratios $W(x)/H(x)=r_\nu(x)$, $V_1(x)/W(x)=r_\nu(x)$ and $V_2(x)/W(x)=r_{-\nu-1}(x)$, respectively. If the lower constant is zero, the assertion reduces to positivity.

Finally, the strict order monotonicity in Lemma~\ref{lem:ratios} and $\nu-(-\nu-1)=2d$ show that $r_\nu(x)-r_{-\nu-1}(x)$ has the sign of $d$ at every $x>0$. Since $V_1(x)-V_2(x)=(r_\nu(x)-r_{-\nu-1}(x))W(x)$, the same is true of the weight difference. If $d>0$, evaluating the $V_1$ minimum polynomial in the two weights gives
\[
 h_n^{V_1}=\int (p_n^{V_1}(x))^2V_1(x)
 >\int(p_n^{V_1}(x))^2V_2(x)\ge h_n^{V_2}.
\]
The strictness comes from the pointwise weight inequality, so it holds also at $n=0$. If $d<0$, reverse the roles; at $d=0$, the weights coincide 
$V_1(x)=V_2(x)=\sqrt x\,W(x)$. Products of the positive norms give the stated determinant comparisons for $n\ge1$, whereas $\Delta_0$ is always one.
\end{proof}

\begin{theorem}[Half-shift determinant and norm bounds]\label{thm:determinants}
Let $(\alpha,\nu)\in\DI$, $M(x)=\sqrt xW(x)=W_{\alpha+1/2,\nu}(x)$. Then, for $n\ge2$,
\begin{equation}\label{eq:det-chain}
 \frac{\Delta_n^M}{\Delta_n^W}\le
 \frac{\sqrt{\Delta_n^{V_1}\Delta_n^{V_2}}}{\Delta_n^W}
 <(b/2)_n.
\end{equation}
The first inequality is the equality exactly when $d=0$ for $n\ge1$. For $n=1$, the final inequality is weak, with equality exactly at $d=0$; for $n=0$, all ratios are one. Additionally,
\begin{equation}\label{eq:half-norm}
 h_n^M<(b/2+n)h_n\quad(n\ge1),
\end{equation}
and the weak bound for $n=0$ is equality exactly when $d=0$.
\end{theorem}
\begin{proof}
By the arithmetic--geometric mean inequality and \eqref{eq:norm-sum},
\[
 \sqrt{h_j^{V_1}h_j^{V_2}}
 \le\frac{h_j^{V_1}+h_j^{V_2}}{2}
 <(b/2+j)h_j\qquad(j\ge1).
\]
At $j=0$, the last inequality is weak since $
h_0^{V_1}+h_0^{V_2}=bh_0$. Dividing by $h_j$ and multiplying over $0\le j<n$ gives the final inequality in \eqref{eq:det-chain} for $n\ge2$. At $n=1$, only the zeroth order moments occur. Substituting $k=0$ in \eqref{eq:modified-moments} gives
\[
 \frac{\Delta_1^{V_1}\Delta_1^{V_2}}{(\Delta_1^W)^2}=\frac{\mu_0^{V_1}\mu_0^{V_2}}{(\mu_0^{W})^2}
 =\frac{b^2}{4}\left(1-\frac{d^2}{(b+1/2)^2}\right)\leq \frac{b^2}{4},
\]
so the upper bound at $n=1$ is an equality precisely at $d=0$.

To compare $M$ with the two modified weights, use the Heine integral
\begin{equation}\label{eq:heine}
 \Delta_n^u=\frac1{n!}\int_{(0,\infty)^n}\prod_{i<j}(x_i-x_j)^2\prod_{i=1}^n u(x_i)\,d\boldsymbol x.
\end{equation}
All terms are integrable by finiteness of the polynomial moments.
Write $D(\boldsymbol x)=\prod_{i<j}(x_j-x_i)$ locally in this calculation. The pointwise relation $M^2(x)=V_1(x)V_2(x)$ gives
\begin{align*}
 n!\Delta_n^M
 &=\int \left(|D(\boldsymbol x)|\prod_{i=1}^n\sqrt{V_1(x_i)}\right)
          \left(|D(\boldsymbol x)|\prod_{i=1}^n\sqrt{V_2(x_i)}\right)d\boldsymbol x\le \big(n!\Delta_n^{V_1}\big)^{1/2}
         \big(n!\Delta_n^{V_2}\big)^{1/2},
\end{align*}
where the integral is over $(0,\infty)^n$ and the last inequality follows upon using the Cauchy--Schwarz inequality and the definition \eqref{eq:heine}. This proves the first inequality in \eqref{eq:det-chain}. For $n\ge1$, equality in Cauchy--Schwarz requires the two factors in the integral to be proportional almost everywhere. Away from the Vandermonde diagonals this requires $\prod_i V_1(x_i)/V_2(x_i)$ to be constant almost everywhere. By Fubini, fix $n-1$ distinct coordinates for which this relation holds for almost every remaining coordinate. All fixed factors are positive, so $V_1(x)/V_2(x)$ must be constant almost everywhere and hence everywhere by continuity. Recall that 
$\frac{V_1(x)}{V_2(x)}=\frac{r_\nu^2(x)}{x}
=\left(\frac{r_\nu(x)}{\sqrt{x}}\right)^2$. By the refined ratio comparison in
Lemma~\ref{lem:ratios}, this ratio is strictly
monotone whenever $d\ne0$ and therefore cannot
be constant. When $d=0$, we have $V_1=V_2=M$.
Hence equality holds precisely at $d=0$ for
$n\ge1$. At $n=0$, all determinant ratios equal one by convention.

For the individual norm bound, the identity $r_\nu(x) r_{-\nu-1}(x)=x$ implies
\[
 \sqrt x\le\frac{r_\nu(x)+r_{-\nu-1}(x)}{2}.
\]
Multiplying by $Q_n^2(x)W(x)$ and integrating, the diagonal identity \eqref{eq:diag-W} gives
\[
 \int Q_n^2(x)M(x)\le\frac12\int Q_n^2(x)(V_1(x)+V_2(x))=(b/2+n)h_n.
\]
However, the integral on the left is not necessarily \(h_n^M\). The polynomial \(Q_n\) is the monic orthogonal polynomial associated with \(W\), not with \(M\). Since \(Q_n\) is also monic and of degree \(n\), it is an admissible candidate in this minimization problem. The minimum property of monic orthogonal polynomials implies,
that $h_n^M\leq\int_0^\infty Q_n^2(x)M(x)\,dx$. The remaining objective is to prove that the first inequality is strict whenever \(n\geq1\). The multiplier $M(x)/W(x)=\sqrt x=r_{-1/2}(x)$ has a nonzero complete Bernstein integral component. Thus, the finite strictness argument of Theorem~\ref{thm:connections} applies, and the monic minimum for $M$ is strictly less than $\int Q_n^2(x)M(x)$ for $n\ge1$. Combining the comparisons proves \eqref{eq:half-norm}. At $n=0$, the only monic polynomial is the constant polynomial \(1\). There is no alternative monic polynomial that can produce a smaller squared norm. Equality in the pointwise arithmetic--geometric mean holds identically precisely at $d=0$, by the order comparison of Lemma~\ref{lem:ratios}. Hence, $\frac{h_0^M}{h_0}\leq\frac b2$,
with equality if and only if \(d=0\). The norm bound is a direct minimization argument, not an inference from determinant convexity.
\end{proof}

A further sensitivity consequence of the parameter differentiation in Theorem~\ref{thm:sensitivity} is worth recording. If $\tau$ is one of the smooth parameter coordinates and $S_\tau(x)=\partial_\tau\log W(x)$, differentiation gives
\[
 \partial_\tau h_n=2\int Q_n(x)(\partial_\tau Q_n)(x)W(x)+\int Q_n^2(x) S_\tau(x) W(x).
\]
The leading coefficient of $Q_n$ is fixed. Thus, $\partial_\tau Q_n$ has degree below $n$, and the first term vanishes. Using the norm product for the determinant, we obtain
\[
 \partial_\tau h_n=\int Q_n^2(x)S_\tau(x)W(x),\qquad
 \partial_\tau\log\Delta_n=\sum_{j=0}^{n-1}\partial_\tau\log h_j.
\]
At fixed $\nu$, normalize the integrand in \eqref{eq:heine} to a probability density by dividing by $n!\Delta_n$. Its unnormalized logarithmic $\alpha$ derivative is $\sum_i\log x_i$. Thus,
\[
 \partial_\alpha\log\Delta_n=\mathbb E\sum_i\log x_i,
 \qquad
 \partial_\alpha^2\log\Delta_n
 =\Var\left(\sum_i\log x_i\right)>0\quad(n\ge1).
\]
The second identity follows by differentiating the normalized expectation. The differentiation is justified by a slightly larger admissible parameter interval as in Theorem~\ref{thm:sensitivity}: the Vandermonde square is a polynomial, and each power of $|\log x_i|$ is absorbed by a small parameter shift. The variance is positive since the joint density is positive away from the diagonals and the sum of logarithms is not constant there. This asserts strict convexity for raw determinants, not for each norm.

\subsection{Jacobi matrices and recurrence coefficients}
Let $p,q$ be polynomial columns for related weights $u,v$, with $q=Cp$, $p=Bq$, and write $xp=J_p p$, $xq=J_q q$. Since the connection coefficients are independent of $x$,
\[
 xq=C(xp)=CJ_pp=CJ_pBq.
\]
Uniqueness of the polynomial expansions gives the first of the following identities:
\begin{equation*}
 J_q=CJ_pB,\qquad J_pG=GJ_p^T,\qquad G=B H_v B^T.
\end{equation*}
For the second identity, the mixed pairing of $xp_i,p_j$ can be calculated in either order:
\[
 (J_pG)_{ij}=\int (xp_i(x))p_j(x)v(x)=\int p_i(x)(xp_j(x))v(x)=(GJ_p^T)_{ij}.
\]
The last identity is the Gram factorization \eqref{eq:G=BHB}. These are the usual triangular modification identities (cf. \cite[Theorem 1.3]{GutlebOlverSlevinsky2025}) in polynomial-column convention.

Passing to the orthonormal columns $\widehat p=H_u^{-1/2}p$ and $\widehat q=H_v^{-1/2}q$ gives
\[
 \widehat p=L\widehat q,\qquad L=H_u^{-1/2}BH_v^{1/2},\qquad
 \widehat J_p=H_u^{-1/2}J_pH_u^{1/2},
\]
with the analogous normalization for $\widehat J_q$. The orthonormal mixed Gram matrix is $\widehat G=H_u^{-1/2}GH_u^{-1/2}=LL^T$. By the same polynomial-column calculation,
\[
 \widehat J_q=L^{-1}\widehat J_p L,\qquad
 \widehat J_p\widehat G=\widehat G\widehat J_p,
\]
where the second identity uses the symmetry of $\widehat J_p$.

The similarity and commutation formulas use only finite sums entrywise: the triangular factors have finite rows, and the Jacobi matrices are tridiagonal. In the Gram commutation formula, the relevant Jacobi column is also finite. The matrices under consideration are infinite. However, a finite leading truncation need not preserve the full identity at the boundary. For instance, the entry $(J_pG)_{N-1,j}$ contains $G_{N,j}$ from the superdiagonal of $J_p$, which is absent in a leading section of size $N$. The transpose coefficient transformations preserve finite polynomial support: if $f=a^Tp$ with $a$ finitely supported, then $f=(B^Ta)^Tq$, and $B^Ta$ remains finitely supported. This guarantees that the change of basis is legitimate on the space of polynomials without requiring boundedness on the entire space \(\ell^2\). No bounded triangular similarity on $\ell^2$ is asserted.

Let $M_x$ be the self-adjoint multiplication operator defined by $(M_xf)(x)=xf(x)$ on $L^2(u)$ with domain $\{f\in L^2(u):xf\in L^2(u)\}$. Its graph norm satisfies
\[
 \|f\|_{M_x}^2=\|f\|_{L^2(u)}^2+\|xf\|_{L^2(u)}^2
 =\int |f(x)|^2(1+x^2)u(x).
\]
For the Macdonald weights considered in this work, each weight has a positive exponential moment in $\sqrt x$. The same is true of $(1+x^2)u$, since if $\int e^{a\sqrt x}u(x)<\infty$ for some $a>0$, then $(1+x^2)e^{a'\sqrt x}\le C e^{a\sqrt x}$ for any $0<a'<a$ and a suitable constant $C$.
The density argument of Theorem~\ref{thm:determinate} applied to $(1+x^2)u$ therefore proves that polynomials are a core for $M_x$: approximation in this weighted $L^2$ norm approximates both $f$ and $xf$ in $L^2(u)$.

The map $U$ sending the coordinate vector $e_j$ of $\ell^2$ to the orthonormal polynomial $\widehat p_j$ is unitary by completeness of the orthonormal polynomials. 
On finitely supported sequences, the symmetric Jacobi matrix represents multiplication by \(x\): $U\widehat J_pa=M_xUa.$
Because finitely supported sequences correspond to polynomials, and because the polynomials form a core for \(M_x\), the closure of the initial Jacobi operator is unitarily equivalent to \(M_x\): $\overline{\widehat J_p}
=U^{-1}M_xU.$ Henceforth, $\widehat J_p$ denotes this
self-adjoint closure.
Consequently, the Jacobi operator on finitely supported sequences is essentially self-adjoint.

For the Macdonald multipliers $r(x)=O(1+\sqrt x)$ and $r$ bounded at zero, every polynomial belongs to the multiplication domains of both $r$ and $xr$, by finiteness of the polynomial moments. Under the same unitary map, $r(\widehat J_p)$ is multiplication by $r$ and
\[
 \widehat G_{ij}=\int\widehat p_i(x)\widehat p_j(x)r(x)u(x)\,dx
 =\langle e_i,r(\widehat J_p)e_j\rangle.
\]
This represents the entries of the mixed Gram matrix, without a boundedness assertion. The spectral functional calculus gives $r(\widehat J_p)=U^{-1}M_r U$ where $M_r$ is defined as $(M_rf)(x)=r(x)f(x)$. Multiplication by $x$ and by $r$ commutes on the common product domain, since both products equal multiplication by $xr$ there. Their spectral projections commute as well. 
This operator statement does not identify $r$ of a finite leading Jacobi section with the exact mixed Gram section: spectral calculus and compression do not in general commute.

For either weight $u=H,W$, denote the corresponding Euler matrix by $\mathsf E_u$ (so $\mathsf E_H=\mathsf E$, $\mathsf E_W=\mathsf A$), with entries $u_{n,j}$, and let $J=J_u$. The product rule for the differential operator gives $E(xf)-xEf=xf$. In operator notation, $[E,M_x]=M_x.$
This is a simple product-rule identity, but its matrix representation produces nontrivial recurrence relations. In polynomial-column convention,
\[
 E(xp)=E(Jp)=J(Ep)=J\mathsf E_u p,\qquad xEp=\mathsf E_u(xp)=\mathsf E_u Jp.
\]
Consequently, the orientation and sign of the commutator are
\begin{equation}\label{eq:commutator}
 J\mathsf E_u-\mathsf E_u J=J.
\end{equation}
Put $s_n=u_{n,n-1}$ for $n\ge1$ and $s_0=0$; entries with negative column index are zero. The Euler matrix is lower triangular with diagonal entries $n$, while $J$ has superdiagonal $1$, diagonal $\beta_n$ and subdiagonal $\gamma_n$ in row $n$. Hence, the diagonal entries of the two products are
\[
 (J\mathsf E_u)_{nn}=n\beta_n+s_{n+1},\qquad
 (\mathsf E_u J)_{nn}=s_n+n\beta_n.
\]
For $n\ge1$, the first subdiagonal entries are
\begin{align*}
 (J\mathsf E_u)_{n,n-1}&=(n-1)\gamma_n+\beta_ns_n+u_{n+1,n-1},\\
 (\mathsf E_u J)_{n,n-1}&=n\gamma_n+\beta_{n-1}s_n+u_{n,n-2}.
\end{align*}
Subtracting in each case and equating to the corresponding entry of $J$ in \eqref{eq:commutator} gives
\begin{align}
 &\beta_n=s_{n+1}-s_n,\label{eq:sum-beta}\\
 &2\gamma_n=u_{n+1,n-1}-u_{n,n-2}+(\beta_n-\beta_{n-1})s_n\quad(n\ge1).\label{eq:subdiag}
\end{align}
In particular $s_n=\sum_{k<n}\beta_k$ by telescoping from $s_0=0$. The products above have finite sums for each entry. These identities thus hold for the infinite matrices entrywise, and within a sufficiently large leading section containing the required row $n+1$.

The relationship between modifications of orthogonality
measures and changes in the associated recurrence
relations has also been investigated from the viewpoint
of recurrence deformations \cite{Alhaidari2002}.

\begin{theorem}[Cumulative recurrence inequality]\label{thm:cumulative}
For each of the square and adjacent OPS on its respective maximal domain, for every $n\ge1$,
\begin{equation}\label{eq:cumulative}
 \beta_n\sum_{k=0}^{n-1}\beta_k>
 \sum_{k=0}^{n-1}\beta_k^2+2\sum_{k=1}^{n}\gamma_k.
\end{equation}
In particular $\beta_n>\beta_0$ for $n\ge1$.
\end{theorem}
\begin{proof}
Sum \eqref{eq:subdiag} from $1$ to $n$. The terms from the second subdiagonal telescope, since $u_{1,-1}=0$, and give
\[
 2\sum_{k=1}^n\gamma_k=u_{n+1,n-1}
 +\sum_{k=1}^n(\beta_k-\beta_{k-1})s_k.
\]
Using $s_0=0$ and \eqref{eq:sum-beta}, summation by parts yields
\begin{align*}
& \sum_{k=1}^n(\beta_k-\beta_{k-1})s_k=\sum_{k=1}^n\beta_ks_k
-\sum_{k=0}^{n-1}\beta_ks_{k+1}={}\beta_ns_n-\beta_0s_1
+\sum_{k=1}^{n-1}
\beta_k(s_k-s_{k+1})\\
& =\beta_ns_n-\sum_{k=0}^{n-1}\beta_k(s_{k+1}-s_k)=\beta_ns_n-\sum_{k=0}^{n-1}\beta_k^2.
\end{align*}
Therefore
\[
 u_{n+1,n-1}=2\sum_{k=1}^n\gamma_k-\beta_n s_n+\sum_{k=0}^{n-1}\beta_k^2.
\]
The second-subdiagonal sign in Theorem~\ref{thm:euler} makes this entry strictly negative. Substitution of $s_n=\sum_{k<n}\beta_k$ proves \eqref{eq:cumulative}. Since $s_n>0$, the Cauchy–Schwarz inequality gives
$\left(\sum_{k=0}^{n-1}\beta_k\right)^2
\leq n\sum_{k=0}^{n-1}\beta_k^2$ or, equivalently, $\sum_{k<n}\beta_k^2\ge s_n^2/n$. Substituting this in \eqref{eq:cumulative} and dividing by $s_n$ gives
\[
\beta_n>\frac1n\sum_{k<n}\beta_k+\frac{2\sum_{k=1}^n\gamma_k}{s_n}.
\]
Since the second term on the right is strictly positive, we also obtain the simpler inequality $\beta_n>\frac{\beta_0+\cdots+\beta_{n-1}}{n}.$ Thus, every recurrence coefficient \(\beta_n\) is strictly greater than the arithmetic mean of all its predecessors.
At $n=1$, this implies $\beta_1>\beta_0$; if all preceding coefficients are at least $\beta_0$, their average is at least $\beta_0$ and the last displayed inequality gives $\beta_n>\beta_0$. Induction proves the last assertion. This does not assert successive monotonicity of $\beta_n$.
\end{proof}

For the square--adjacent pair on $\Dminus$ let $t_n=h_n^W/h_n^H$. The ratio of the two norm formulas for $\gamma_n$ in \eqref{eq:recurrence} gives the first identity below. Let $s_n^H$ and $s_n^W$ denote the negatives of the
subleading coefficients of $P_n$ and $Q_n$,
respectively. From \eqref{eq:connections}, comparison of the coefficients of $x^{n-1}$ in $Q_n(x)=P_n(x)+C_{n,n-1}P_{n-1}(x)+\cdots$ shows that $ s_n^W-s_n^H=-C_{n,n-1}$. Using $\beta_n=s_{n+1}-s_n$ from
\eqref{eq:sum-beta} gives the second identity below. Thus
\begin{equation*}
 \frac{\gamma_n^W}{\gamma_n^H}=\frac{t_n}{t_{n-1}},\qquad
 \beta_n^W-\beta_n^H=C_{n,n-1}-C_{n+1,n},
\end{equation*}
where the first formula requires $n\ge1$ and $C_{0,-1}=0$. Summation over $0\le k<n$ telescopes to $\sum_{k<n}(\beta_k^W-\beta_k^H)=-C_{n,n-1}>0$ for $n\ge1$. Therefore, $\sum_{k=0}^{n-1}\beta_k^W
>
\sum_{k=0}^{n-1}\beta_k^H,
~ n\geq1.$
The same argument gives the cumulative comparison for the pairs $(W, V_1)$ and $(W, V_2)$ throughout $\DI$.

When $\nu>0$, Theorem~\ref{thm:norms} gives $\nu<t_j<c+j$ for $j\ge1$ and $t_0=c>\nu$ because admissibility implies \(\alpha>-1\). Combining the lower bound for one norm ratio with the upper bound for the other yields
\[
 \frac{\nu}{c+n-1}<\frac{\gamma_n^W}{\gamma_n^H}<\frac{c+n}{\nu}\quad(n\ge1).
\]
At $n=1$, the exact value $t_0=c$ gives the sharper upper bound $(c+1)/c$, with lower bound $\nu/c$. These are ratio and cumulative inequalities. We do not claim termwise cross-family ordering.

\begin{theorem}[Explicit recurrence lower bounds]\label{thm:jensen}
For $n\ge0$, put $F_\nu(x)=r_\nu(x)+r_{-\nu-1}(x)$. The notation $r_\nu^{-1}$ and $F_\nu^{-1}$ denotes inverse functions (not reciprocals). On $\Dminus$ and $\DI$, respectively,
\begin{align}
 \beta_n^H&>r_\nu^{-1}(c+n),& \beta_n^W&>F_\nu^{-1}(b+2n),\label{eq:jensen-inverse}\\
 \beta_n^H&>(c+n)(c+n-\nu-1),&
 \beta_n^W&>\frac{(b+2n)^2-d^2}{4}.\label{eq:jensen-explicit}
\end{align}
For fixed admissible parameters, the respective $\liminf_{n\to\infty}\beta_n/n^2$ are at least $1$. In particular, at the reflection fixed point, $\beta_n^W>(n+b/2)^2$.
\end{theorem}
\begin{proof}
First, the integral representation \eqref{eq:CBF} yields
\[
 r_\lambda'(x)=\int\frac{s}{(x+s)^2}\,d\sigma_\lambda(s)>0,
 \qquad
 r_\lambda''(x)=-2\int\frac{s}{(x+s)^3}\,d\sigma_\lambda(s)<0.
\]
For $x$ in a compact positive interval the differentiated kernels are bounded by constants times $(1+s)^{-1}$, so the representation justifies differentiation. Strictness follows from the nonzero measure on $(0,\infty)$. Thus, both $r_\nu$ and $F_\nu$ are strictly increasing and strictly concave.

On $\Dminus$, use the probability density $P_n^2(x)H(x)/h_n^H$. By \eqref{eq:recurrence}, we have 
\[\begin{aligned}
\int_0^\infty xP_n^2(x)H(x)\,dx
&={}\int_0^\infty P_{n+1}(x)P_n(x)H(x)\,dx+\beta_n^H\int_0^\infty P_n^2(x)H(x)\,dx\\ &\quad+\gamma_n^H\int_0^\infty P_{n-1}(x)P_n(x)H(x)\,dx.
\end{aligned}\]
By orthogonality, the first and third terms vanish. Consequently, $\int_0^\infty xP_n^2(x)H(x)\,dx
=\beta_n^Hh_n^H$. Dividing by \(h_n^H\),
\[
\mathbb E[x]
=\frac1{h_n^H}\int_0^\infty xP_n^2(x)H(x)\,dx
=\beta_n^H.
\]
Recall that $r_\nu(x) H(x)=W(x)$. Using \eqref{eq:diag-H}, its expectations satisfy
\[
 \mathbb E [r_\nu(x)]=\frac1{h_n^H}\int_0^\infty
r_\nu(x)P_n^2(x)H(x)\,dx=\frac{1}{h_n^H}\int P_n^2(x)W(x)=c+n.
\]
Similarly, on $\DI$ use the probability density $Q_n^2(x)W(x)/h_n$; \eqref{eq:recurrence} and the identity \eqref{eq:diag-W} gives
\[
 \mathbb E [x]=\beta_n^W,\qquad
 \mathbb E [F_\nu(x)]=\frac{1}{h_n}\int Q_n^2(x)(V_1(x)+V_2(x))=b+2n.
\]
since $F_\nu(x) W(x)
=(r_\nu(x)+r_{-\nu-1}(x))W(x)
=V_1(x)+V_2(x)$. Both distributions are nondegenerate because their densities are positive except at finitely many zeros. For a strictly concave function \(g\) and a nondegenerate random variable \(X\), Jensen's inequality $g(\mathbb E[X])>\mathbb E[g(X)]$ implies
\begin{align}\label{eq:Jensen}
 r_\nu(\beta_n^H)>c+n,\qquad F_\nu(\beta_n^W)>b+2n.
\end{align}
By \eqref{eq:CBF} and the endpoint limits, the increasing ranges of $r_\nu$ and $F_\nu$ are, respectively,
\[
 (\max(\nu,0),\infty),\qquad
 (\max(\nu,0)+\max(-\nu-1,0),\infty).
\] The targets belong to these ranges because they are finite expectations of functions strictly exceeding the lower endpoints. Applying the increasing inverse functions proves \eqref{eq:jensen-inverse}.

To pass to explicit bounds, differentiate $r_\nu(x)=\rho_{\nu+1}(x)/\rho_\nu(x)$ using \eqref{eq:rho-shift}. In particular, $(E\rho_{\nu+1})(x)=(\nu+1-r_{\nu+1}(x))\rho_{\nu+1}(x)$ and the quotient rule gives
\[\begin{aligned}
(Er_\nu)(x)
&=
\frac{(E\rho_{\nu+1})(x)\rho_\nu(x)
-\rho_{\nu+1}(x)(E\rho_\nu)(x)}
{\rho_\nu^2(x)}\\ &=
\frac{\rho_{\nu+1}(x)}{\rho_\nu(x)}
\left[
(\nu+1-r_{\nu+1}(x))-(\nu-r_\nu(x))
\right].
\end{aligned}\]
Since \((Er_\nu)(x)=xr_\nu'(x)\) and $r_{\nu+1}(x)=\nu+1+x/r_\nu(x)$, we get
\[
 xr_\nu'(x)=r_\nu(x)\big(1-r_{\nu+1}(x)+r_\nu(x)\big)=r_\nu^2(x)-\nu r_\nu(x)-x.
\]
This is a Riccati-type differential equation for the Bessel quotient \(r_\nu\). Dividing by $r_\nu$ and using $r_\nu(x) r_{-\nu-1}(x)=x$ yields
\[
 r_\nu(x)-r_{-\nu-1}(x)=\nu+\frac{xr_\nu'(x)}{r_\nu(x)}.
\]
Consider the function $g_\nu(x)=\frac{r_\nu(x)}{\sqrt{x}}$. Logarithmic differentiation and multiplication by $x$ yields $\frac{xg_\nu'(x)}{g_\nu(x)}
=\frac{xr_\nu'(x)}{r_\nu(x)}-\frac12$. Following the statement and the covariance proof of Lemma~\ref{lem:ratios}: If $d>0$, order monotonicity makes the difference $r_\nu(x)-r_{-\nu-1}(x)$ positive, while strict decrease of $r_\nu(x)/\sqrt x$ gives $xr_\nu'(x)/r_\nu(x)<1/2$, so the difference is less than $d=\nu+1/2$. If $d<0$, the difference is negative by order monotonicity, while strict increase of the quotient gives $xr_\nu'(x)/r_\nu(x)>1/2$, so the difference is greater than $d$. At $d=0$, the two ratios coincide. Hence $|r_\nu(x)-r_{-\nu-1}(x)|\le |d|$, and
\[
 F_\nu(x)^2=(r_\nu(x)-r_{-\nu-1}(x))^2
+4r_\nu(x) r_{-\nu-1}(x)=4x+(r_\nu(x)-r_{-\nu-1}(x))^2\le4x+d^2.
\]
Evaluating at $x=\beta_n^W$ and combining with strict Jensen (both sides of $F_\nu(\beta_n^W)>b+2n$ are positive) gives
\[
 (b+2n)^2<F_\nu(\beta_n^W)^2\le4\beta_n^W+d^2,
\]
which proves the adjacent bound in \eqref{eq:jensen-explicit}. If its right side is nonpositive, positivity of $\beta_n^W$ is stronger. For $d=0$, the displayed bound reduces to $(n+b/2)^2$.

For the square bound, the upper logarithmic slope in \eqref{eq:ratio-slopes} with $h=1$ gives $xr_\nu'(x)<r_\nu(x)$. Substituting the Riccati identity gives
\[
 x>r_\nu(x)\big(r_\nu(x)-\nu-1\big).
\]
For $y=c+n>0$, we want to prove $\beta_n^H>y(y-\nu-1).$
If $y\le\nu+1$, then $y(y-\nu-1) \leq 0$, but the recurrence coefficient is strictly positive, i.e., $\beta_n^H > 0$ so $\beta_n^H > y(y-\nu-1)$ follows. Next, if $y>\nu+1$, the function $t\mapsto t(t-\nu-1)$ strictly increases on $[y,\infty)$, and strict Jensen \eqref{eq:Jensen} gives $r_\nu(\beta_n^H)>y$. Consequently
\[
 \beta_n^H>r_\nu(\beta_n^H)\big(r_\nu(\beta_n^H)-\nu-1\big)
 >y(y-\nu-1),
\]
which completes \eqref{eq:jensen-explicit}. Finally, dividing the explicit bounds in
\eqref{eq:jensen-explicit} by $n^2$ gives
\[
 \frac{\beta_n^H}{n^2}
 >
 \frac{(c+n)(c+n-\nu-1)}{n^2}, \quad  \frac{\beta_n^W}{n^2}
 >
 \frac{(b+2n)^2-d^2}{4n^2}.
\]
Since both right-hand sides tend to $1$ as
$n\to\infty$, we obtain $ \liminf_{n\to\infty}\frac{\beta_n^H}{n^2}\ge1$, \break $
 \liminf_{n\to\infty}\frac{\beta_n^W}{n^2}\ge1.$
These inequalities establish quadratic lower
growth, but do not determine the full asymptotic
behavior of the recurrence coefficients.
\end{proof}

\section{Associated transforms and multiple-orthogonality connections}\label{sec:associated}
\subsection{Finite associated and differential representations}
The arbitrary-polynomial associated transform used here is inherited from the ultra-exponential construction in \cite{YakubovichPrudnikov}. For any real $\lambda$ define
\[
 \mathfrak A_n^{[\lambda]}(t)=\sum_{k=0}^n q_{n,k}(-1)^k k!t^kL_k^\lambda(t),
\]
where $q_{n,k}$ are the monic coefficients of \eqref{eq:hankel-system}. This polynomial is monic of degree $2n$. Applying \eqref{eq:laguerre-kernel} termwise proves, for every real $\lambda$ and $x>0$,
\begin{equation}\label{eq:associated-transform}
 Q_n(x)\rho_\lambda(x)=\int_0^\infty t^{\lambda-1}e^{-t-x/t}\mathfrak A_n^{[\lambda]}(t)\,dt.
\end{equation}
All terms are absolutely integrable at fixed $x$, even when $\lambda\le-1$. The adjacent-natural choices are $\lambda=\nu,\nu+1$. They need not coincide: the Laguerre order-shift identity gives
\[
 \mathfrak A_n^{[\nu+1]}(t)-\mathfrak A_n^{[\nu]}(t)=\sum_{k=1}^n q_{n,k}(-1)^k k!t^kL_{k-1}^{\nu+1}(t).
\]

Expand $\mathfrak A_n^{[\lambda]}(t)=\sum_{j=0}^{2n}H_{n,j}^{[\lambda]}L_j^\lambda(t)$. The coefficients are given by finite basis conversion using
\[
 L_k^\lambda(t)=\sum_{\ell=0}^k\frac{(-1)^\ell}{\ell!}\binom{k+\lambda}{k-\ell}t^\ell,\qquad
 t^m=m!\sum_{j=0}^m(-1)^j\binom{m+\lambda}{m-j}L_j^\lambda(t).
\]
In particular $H_{n,2n}^{[\lambda]}=(2n)!$. The differential kernel identity used in \cite[Eqs.~(2.28)--(2.29)]{YakubovichPrudnikov} is
\begin{equation*}
 \int_0^\infty t^{\lambda-1}e^{-t-x/t}L_j^\lambda(t)\,dt
 =\frac{1}{j!}D_x^j[x^j\rho_\lambda(x)],\qquad \lambda\in\R,\quad x>0.
\end{equation*}
To check the all-real-order statement directly, insert the algebraic Laguerre Rodrigues formula and integrate by parts $j$ times. The derivative of $t^{-1}e^{-x/t}$ of order $j$ equals $(-1)^jj!t^{-j-1}e^{-x/t}L_j^0(x/t)$ by Leibniz' rule. The resulting integral is exactly the integral obtained by differentiating $x^j\rho_\lambda(x)/j!$ in $x$ by Leibniz' rule. The boundary products vanish by the fixed-$x$ exponential factors, and the $x$ differentiations are dominated on compact positive intervals by $e^{-x_0/t-t}$ times powers of $t$. Thus no continuation in the order or classical Laguerre inner product at negative order is needed.

Consequently \eqref{eq:associated-transform} gives
\begin{equation}\label{eq:finite-differential}
 Q_n(x)=\frac{1}{\rho_\lambda(x)}\sum_{j=0}^{2n}\frac{H_{n,j}^{[\lambda]}}{j!}D_x^j[x^j\rho_\lambda(x)]
 \qquad(\lambda=\nu,\nu+1).
\end{equation}
This is a finite differential representation, not an intrinsic Rodrigues formula in the product weight: its coefficients depend on the previously determined monic coefficients. Both transformations are specializations of arbitrary-polynomial identities.

\subsection{Multiple orthogonality and the scalar boundary index}
For nonnegative base order $\nu$, the type-I Macdonald coefficient polynomials of Van Assche and Yakubovich \cite[Theorem 3]{VanAsscheYakubovichMacdonald}, at their auxiliary parameter $0$, satisfy
\begin{align*}
 D_x^{2r}[x^{2r}\rho_\nu(x)]&=A_{r,r-1}^0(x)\rho_\nu(x)+B_{r,r-1}^0(x)\rho_{\nu+1}(x),\\
 D_x^{2r+1}[x^{2r+1}\rho_\nu(x)]&=A_{r,r}^0(x)\rho_\nu(x)+B_{r,r}^0(x)\rho_{\nu+1}(x),
\end{align*}
with boundary convention $A_{0,-1}^0=1,B_{0,-1}^0=0$. Substitution in \eqref{eq:finite-differential} for $\lambda=\nu$ writes $Q_n(x)\rho_\nu(x)$ as a polynomial combination of the two Macdonald functions. They are polynomially independent: a nontrivial dependence would make $r_\nu$ rational, incompatible with $r_\nu(x)\sim\sqrt x$ at infinity. Hence, on the source-supported range $\nu\ge0,\alpha>-1$,
\begin{equation*}
 Q_n(x)=\sum_{r=0}^n\frac{H_{n,2r}^{[\nu]}}{(2r)!}A_{r,r-1}^0(x)
 +\sum_{r=0}^{n-1}\frac{H_{n,2r+1}^{[\nu]}}{(2r+1)!}A_{r,r}^0(x).
\end{equation*}
This finite re-expression does not identify the scalar family with the classical type-II Macdonald polynomials. Likewise the three-weight system in \cite[Section 5; see the Addendum in arXiv:2006.11752v3, Section 6]{Yakubovich2021Composition} contains the square and adjacent products, but activating only the adjacent component imposes precisely the scalar conditions, not new non-boundary multiple orthogonality.

A broader embedding is obtained in the hypergeometric-moment framework of Wolfs \cite[Section 3.1, Definition 2.1 and Theorem 3.11]{WolfsHypergeometricMoments}. After $y=4x$ take numerator and denominator parameter vectors
\[
 \vec a=(\alpha+\nu,\alpha,\alpha+2\nu+1),\qquad
 \vec b=(\alpha+\nu+1/2).
\]
All entries exceed $-1$ on $\DI$, and the first numerator parameter is below the denominator parameter. The unit-mass pushed-forward density $g(y)=W(y/4)/(4\mu_0)$ has the Mellin transform
\[
 \int_0^\infty y^{s-1}g(y)\,dy=\frac{1}{m_0}
 \frac{\Gamma(s+\alpha+\nu)\Gamma(s+\alpha)\Gamma(s+\alpha+2\nu+1)}{\Gamma(s+\alpha+\nu+1/2)},
\]
where $m_0$ is the gamma quotient on the right at $s=1$ before division. This agrees with the normalized base weight of Wolfs on the common direct Mellin half-plane $\Re s>\max(0,-\nu,-2\nu-1)-\alpha$, which contains $1$. Equality of the Mellin transforms on $\Re s=1$ gives equality of the densities almost everywhere by Fourier uniqueness after $y=e^t$. Alternatively the Stieltjes determinacy proved above identifies the measures from their normalized moments.

Thus $\widehat Q_n(y)=4^nQ_n(y/4)$ is the monic scalar polynomial for the normalized Wolfs base weight. In the weight ordering $(w_1,v_1,v_2)$ with $v_1$ the base weight, this is the formal boundary index $(0,n,0)$. The near-diagonal and second-block step-line hypotheses of Wolfs's Theorem~3.11 cover $n=0,1$, but not $n\ge2$ for this boundary index. This is a limitation of that theorem's stated coverage, not a nonexistence assertion about other scalar representations.

\section{Concluding remarks}\label{sec:conclusions}
The adjacent Macdonald-product family admits maximal-domain composition orthogonality, together with a classical finite Laguerre realization after reflection. The scalar measure is Stieltjes and Hamburger determinate, its polynomials are complete in $L^2$, and the two invariant parameters identify its complete monic sequence. The main structural conclusions are strict simultaneous square--adjacent zero interlacing, strict canonical zero sensitivity with negative fixed-point curvature, and finite-shift interlacing on sufficient ranges. The strict connection coefficients and Euler structure, including the two-order product extension, follow from the classical Stieltjes quotient formula, complete Bernstein multipliers and a finite strict-sign argument within established M-matrix measure-modification theory. Together with the known differential identities, these lead to norm and determinant bounds and cumulative and explicit recurrence inequalities on the respective admissibility domains. Intrinsic scalar Rodrigues formulas, explicit boundary-index formulas, sharp finite-shift ranges, individual recurrence monotonicity and complete recurrence asymptotics remain outside the results established here.

\appendix
\section{A reciprocal-weight estimate and an exact illustration}\label{app:reciprocal}
On $\Dminus$, the identity $\mathcal H[P_nQ_n]=h_n^H$ and weighted Cauchy--Schwarz give, whenever the reciprocal integral is finite,
\begin{equation*}
 \frac{h_n^W}{h_n^H}>
 \left[\frac{1}{h_n^H}\int_0^\infty \frac{P_n^2(x)}{r_\nu(x)}H(x)\,dx\right]^{-1}.
\end{equation*}
Indeed equality would require $r_\nu(x) Q_n(x)$ proportional to $P_n$, impossible since $P_n(x)/\allowbreak Q_n(x)\to1$ and $r_\nu(x)\sim\sqrt x$ at infinity. The reciprocal integral has no extra tail restriction. Since $P_n(0)\ne0$, the origin behavior of $H(x)/r_\nu(x)=x^\alpha\rho_\nu^3(x)/\allowbreak\rho_{\nu+1}(x)$ gives the exact conditions
\[
\begin{array}{c|c}
\nu\text{ range}&\text{condition}\\\hline
\nu\ge0&\alpha>-1\\
-1<\nu<0&\alpha>-1-3\nu\\
\nu=-1&\alpha>2\\
\nu<-1&\alpha>-2\nu.
\end{array}
\]
At $\nu=0$ the origin has a third power of the logarithm. At $\nu=-1$ and $\alpha=2$ the integrand is asymptotic to a positive constant times $1/[x\log(1/x)]$; the substitution $t=\log(1/x)$ gives the divergent integral $\int_{\log(1/\varepsilon)}^\infty dt/t$ for $0<\varepsilon<1$. Thus no boundary equality is included. For $\nu>0$ the bound improves the lower bound $\nu$, because $1/r_\nu(x)<1/\nu$ pointwise. For nonpositive orders it is positive on its finite subdomain but gives no quantitative estimate when the integral diverges.

\begin{example}
At $(\alpha,\nu)=(0,0)$ the raw mass is $\mu_0=1/2$ by \eqref{eq:moments}. The normalized moments $\mu_k/\mu_0$, $k=0,1,2,3$, from \eqref{eq:normalized} are $1,1/3,2/5,36/35$. Solving the exact rational moment system \eqref{eq:hankel-system} gives
\[\begin{gathered}
 Q_1(x)=x-\frac13,\qquad Q_2(x)=x^2-\frac{282}{91}x+\frac{288}{455},\\
 (EQ_2)(x)=2Q_2(x)+\frac{282}{91}Q_1(x)-\frac{106}{455}Q_0(x).
\end{gathered}\]
The reflected parameters $(1,-1)$ produce exactly these polynomials and Euler coefficients, although the unmodified lower square is inadmissible there. This illustrates the importance of the full-domain formulation in Theorem~\ref{thm:euler}. The example is calculated from moments in exact arithmetic; the theorem does not rely on numerical evidence.
\end{example}

\section*{Declarations}

\noindent\textbf{Funding declaration.}
This research did not receive any specific grant from funding
agencies in the public, commercial, or not-for-profit sectors.

\medskip

\noindent\textbf{Data Availability.}
Data sharing is not applicable to this article as no datasets
were generated or analysed during the current study.

\medskip

\noindent\textbf{Conflict of Interest.}
There is no conflict of interest related to this manuscript.

\medskip

\noindent\textbf{Competing Interest.}
The authors have no relevant financial or non-financial
interests to disclose.

\medskip

\noindent\textbf{Usage of Generative AI.}
The authors have not used any Generative AI tools in writing
this manuscript.

\medskip

\noindent\textbf{Authors' Contribution.}
All authors contributed equally. All authors read and approved
the final manuscript.

\section*{Acknowledgment}

\noindent S.K.: This work was supported by Saint Petersburg State
University (research project 161726127) and was carried out within the state
assignment for the Institute for Applied Mathematics, Far Eastern Branch of the
Russian Academy of Sciences (No.~075-00460-26-00).\\

\bibliographystyle{abbrv}
\bibliography{references}
\end{document}